\documentclass{article}
\usepackage[utf8]{inputenc} \usepackage[T1]{fontenc}    \usepackage[english]{babel}

\usepackage{amsfonts}
\usepackage{nicefrac}       \usepackage{microtype}      \usepackage{lmodern}
\usepackage{amssymb,amsmath,amsthm}
\usepackage{mathtools}
\usepackage{stmaryrd}
\SetSymbolFont{stmry}{bold}{U}{stmry}{m}{n}
\usepackage{bbm,bm}
\usepackage{latexsym}
\usepackage{xcolor}

\usepackage{enumerate}
\usepackage{verbatim}
\usepackage{booktabs}       

\usepackage{url}            \usepackage[colorlinks=true]{hyperref}
\usepackage[numbers,sort&compress,square,comma]{natbib}
\usepackage[capitalise,noabbrev]{cleveref}

\usepackage{parskip}
\usepackage{geometry}
\usepackage[short]{optidef}
\usepackage{algorithm} 
\usepackage{algorithmic}  
\usepackage[algo2e]{algorithm2e} 
\usepackage{thmtools}

\declaretheorem{theorem}

\declaretheorem{lemma}
\declaretheorem{proposition}

\declaretheoremstyle[qed=$\square$]{definitionwithend}
\declaretheorem[style=definitionwithend]{definition}

\declaretheorem[style=definitionwithend]{remark}

\crefname{assumption}{Assumption}{Assumptions} \usepackage{graphicx}
\usepackage{subfig}

\definecolor{gold}{rgb}{0.85,0.65,0}

\newcommand{\by}{\times}
 
\newcommand{\norm}[1]{\ensuremath{\left\lVert #1 \right\rVert}}
\newcommand{\ip}[1]{\ensuremath{\left\langle #1 \right\rangle}}
\newcommand{\grad}{\ensuremath{\nabla}}

\newcommand{\set}[1]{\left\{#1\right\}}

\newcommand{\mb}{\mathbf}

\def\R{{\mathbb{R}}}

\def\bC{{\mathbf{C}}}

\def\bG{{\mathbf{G}}}
\def\bH{{\mathbf{H}}}

\def\bJ{{\mathbf{J}}}

\def\bL{{\mathbf{L}}}

\def\cA{{\cal A}}

\def\cC{{\cal C}}

\def\cE{{\cal E}}

\def\cI{{\cal I}}

\def\cL{{\cal L}}

\def\cP{{\cal P}}

\DeclareMathOperator*{\argmin}{arg\,min}

\DeclareMathOperator{\Diag}{Diag}

\DeclareMathOperator{\tr}{tr}

\DeclareMathOperator{\spann}{span}

\DeclareMathOperator{\conv}{conv}

\newcommand{\framedheader}[3]{
  \framebox[\textwidth]{
    \vbox{
      \vspace{2mm}
      \hbox to \textwidth {\hspace{1em}\today #1 \hfill #2\hspace{1em}}
      \vspace{4mm}
      \hbox to \textwidth {\hfill \Large{#3} \hfill}
      \vspace{2mm}
    }
  }
  \vspace*{4mm}
} \usepackage{soul}

\usepackage{mathdots}

\ifdefined\iflatexml
  \renewcommand{\vdots}{⋮}
\fi

\newcommand{\notebookurl}{https://github.com/alexlihengwang/Small_Gap_PEP}
\newcommand{\nbref}[1]{\href{\notebookurl}{\texttt{Notebook #1}}}

\declaretheorem{conjecture}

\let\by\undefined
\let\bf\undefined

\newcommand{\bf}{\mathbf{f}}
\newcommand{\bx}{\mathbf{x}}
\newcommand{\bg}{\mathbf{g}}
\newcommand{\by}{\mathbf{y}}
\newcommand{\bv}{\mathbf{v}}

\newcommand{\LMO}{\texttt{LMO}}
\newcommand{\FOO}{\texttt{FOO}}

\begin{document}

\title{
Performance Estimation for Horizon-Independent and Non-Euclidean Algorithm Design
}
\author{
    Dongxuan He\footnote{Purdue University, \texttt{he711@purdue.edu}}
    \and
    Lucca Mo\footnote{Purdue University, \texttt{mo69@purdue.edu}}
    \and
    Alex L.\ Wang\footnote{Purdue University, Daniels School of Business, \texttt{wang5984@purdue.edu}}
}
	\date{\today}
\maketitle

\begin{abstract}
    The Performance Estimation Problem (PEP) offers a computer-assisted framework for discovering novel first-order methods. 
This paper explores methodological extensions of the standard PEP framework 
allowing one to enforce useful practical properties such as horizon independence, parameter independence, and  validity in non-Euclidean geometries for the discovered algorithms.
We develop these ideas in the setting of projection-free smooth convex optimization and construct new projection-free first-order methods that are parameter-independent and horizon-independent. Our new algorithms converge with rate $(1+\epsilon)LD^2/N$ in the Euclidean setting (for any $\epsilon>0$) and $1.91LD^2/N$ in the non-Euclidean setting up to lower order terms, where $L$ is the smoothness of the objective function and $D$ is the diameter of the domain. These rates improve upon the standard $2LD^2/N$ convergence rate of the Frank--Wolfe algorithm.
 \end{abstract}

\section{Introduction}

Performance estimation programming~\cite{drori2012PerformanceOF} has become a powerful computer-assisted approach for designing and analyzing first-order methods. Given a fixed algorithm, the \emph{performance estimation problem} (PEP) asks for the worst-case behavior of the algorithm and is often tractable. By solving an outer \emph{algorithm design problem} (ADP), this machinery can be used to discover new first-order methods.

This approach has led to the discovery of optimal algorithms for Euclidean smooth strongly convex optimization~\cite{jang2024composite,upadhyaya2026optimal,kim2016optimized,drori2017exact}, using only gradient descent~\cite{grimmer2024composing,zhang2024acceleratedgradientdescentconcatenation,altschuler2023accelerationPartI}, for computing fixed points of nonexpansive operators~\cite{Lieder2020OnTC,park2022exact}, among other problems.

This methodology, however, has two important limitations.

First, standard applications of PEP are \emph{horizon-dependent}.
One typically fixes an optimization horizon $N$, then solves the algorithm design problem to discover the optimal $N$-step first-order method minimizing a bound on the suboptimality (or some other performance measure) at the $N$th iterate.
Unfortunately, the optimized methods may depend heavily on the horizon $N$ and/or require storage scaling in $N$. Furthermore, these optimal methods may not provide bounds on the suboptimality at intermediate iterates.
Notable exceptions to horizon-dependent PEP include~\cite{weibel2026optimized,grimmer2024accelerated,Grimmer2023-long}, which we discuss in the related work.

To address this shortcoming, this paper develops a different way to use PEP for algorithm design. Rather than optimizing an entire $N$-step algorithm, we will instead optimize a composable $n$-step \emph{parameterized block}.
Imagine at the beginning of a block that the input suboptimality, $f(x_0)- f(x_\star)$, is bounded by $\kappa\delta$, where $\kappa$ is some instance-dependent normalization factor.
We will adapt both the PEP and the ADP to design an algorithmic block parameterized by $\delta$ with output $x_n$ satisfying
\begin{align*}
    f(x_n)- f(x_\star)\leq \kappa \rho(\delta),
\end{align*}
for some function $\rho$.
This output can then be used as the initial iterate of the next block with input suboptimality $\kappa\rho(\delta)$.
The corresponding block algorithm, which repeatedly applies this parameterized block, provides a bound on the suboptimality at the end of every block that depends asymptotically only on the behavior of $\rho(\delta)$ as $\delta\to 0$. Thus, rather than attempting to minimize the output suboptimality $\rho(\delta)$ for any fixed $\delta$, we will instead optimize the asymptotic behavior of $\rho$.
We refer to this as the \emph{small-gap} ADP.
Methods constructed in this way are automatically horizon independent, have storage requirement depending only on $n$, and provide a guarantee on the suboptimality after every $n$ iterations.

A second limitation is that the strength of the PEP 
and the algorithms derived from the associated ADP
depends on the availability of strong \emph{interpolation conditions}. 
Interpolation conditions~\cite{taylor2017interpolation,Ryu2020tightSplittingContraction} are necessary conditions for a set of oracle responses to be realized by a valid instance from a given problem class. For example, \citet{taylor2017interpolation} provide necessary and sufficient interpolation conditions for unconstrained $L$-smooth $\mu$-strongly convex optimization in the Euclidean setting. These conditions can be used to reformulate the PEP in that setting as a finite-dimensional semidefinite program (SDP).
In many non-Euclidean settings, however,
exact interpolation conditions are 
unavailable, and using the obvious necessary conditions may lead to weak relaxations and weak algorithms.

To address this shortcoming, 
we consider a sequence of increasingly strong necessary conditions, where we impose the natural necessary condition not only at the usual iterates but also at additional \emph{analysis-only auxiliary points}. 
Optimizing over these auxiliary points gives increasingly strong necessary conditions and allows us to numerically inspect convergence of the sequence of relaxations.

\subsection{Projection-free smooth convex optimization}

Projection-free smooth convex optimization provides a useful setting in which to develop these methodologies. 
We consider smooth convex optimization over a compact convex set
\begin{align}
    \label{eq:constrained_optimization}
    \min_{x\in C} f(x)
\end{align}
in the projection-free oracle model. Here,
$f:\R^d\to\R$ is a differentiable convex function.
An algorithm may access the objective function $f$ through a first-order oracle (\FOO) and the feasible region through a linear minimization oracle (\LMO).
This model includes the Frank--Wolfe method and is particularly relevant when linear optimization over $C$ is substantially cheaper than projection onto $C$ (see~\cite{braun2025conditional} for a survey on Frank--Wolfe algorithms and projection-free methods).

If $f$ is $L$-smooth and $C$ has diameter $D$ in some norm, then the classical Frank--Wolfe method guarantees\footnote{
See \cite{jaggi2013revisiting} for a modern proof.}
\begin{align}
    \label{eq:fw_guarantee}
    \frac{f(x_n) - f(x_\star)}{LD^2} \leq \frac{2}{n+2}.
\end{align}
This $O(1/n)$ convergence is known to be optimal up to constants. Indeed, \cite{lan2013complexity} construct instances with constant diameter and smoothness for which any \LMO-\FOO{} algorithm yields $f(x_n) - f(x_\star)\gtrsim \frac{1}{4n}$.

Many variants of Frank--Wolfe based on ideas such as line search, gradient aggregation, momentum, and away steps have been studied (see \cite{braun2025conditional} and references therein). Some of these variants provide strictly better guarantees than~\eqref{eq:fw_guarantee} under additional assumptions. However, to the best of our knowledge, no method provably improves the leading constant $2$ in~\eqref{eq:fw_guarantee} in the general smooth $f$ convex $D$ setting.\footnote{\cite{taylor2017composite} provide numerical evidence using the PEP framework that in the Euclidean setting, the standard Frank--Wolfe algorithm converges at a rate $\frac{f_n - f_\star}{LD^2} \lesssim \frac{c}{n}$ for some $c\in[2/3,1]$.}

This paper constructs
horizon-independent, parameter-free, projection-free methods with strictly smaller leading constants.
In the Euclidean setting, a block of length $n$ yields leading constant
$\frac{n+1}{n}$ and we show that this leading constant is optimal within our framework.
In the intrinsic geometry setting, a block of length $2$ yields a leading constant of at most $1.91$ (\cref{thm:intrinsic_rational_block}).

\subsection{Related work}

The work most closely related to ours is that of \citet{weibel2026optimized}. Both papers use PEP to design projection-free first-order methods, and our fixed-step algorithm class (see \cref{sec:preliminaries}) is the offline analogue of their class with $\beta=0$~\cite[Eq.~(1)]{weibel2026optimized}. For their online regret criterion, linear losses suffice for the worst-case analysis, so their PEP only requires bounds on individual gradient norms. In our offline setting, interpolation inequalities couple the oracle responses across iterations by requiring them to come from a single smooth convex function.
In the Euclidean setting, both papers use numerically motivated sparsity restrictions on the dual certificates to obtain convex finite-horizon ADPs, whose solutions unfortunately turn out to be horizon-dependent and difficult to express in closed form. To obtain a horizon-independent method, \citet{weibel2026optimized} fix a one-step online Frank--Wolfe algorithm and use a PEP to search for a potential based proof. 
An analytic anytime method is then suggested by the PEP solution. Our small-gap ADP jointly designs a parametric block algorithm and directly optimizes the asymptotic convergence guarantee of the resulting repeated-block method (but fixes the potential function in advance). 
The two papers also treat different questions in the non-Euclidean geometry. \citet{weibel2026optimized} extend their Follow-The-Regularized-Leader regret proof that they numerically discovered in the Euclidean setting to the non-Euclidean setting~\cite[Appendix~C.3]{weibel2026optimized}. 
In our paper, we rewrite the PEP and the ADP directly in the non-Euclidean setting using auxiliary interpolation points, thus allowing the ADP to numerically discover algorithms in the non-Euclidean setting.

Our block construction also builds on earlier work on gradient descent with long steps. \citet*{Grimmer2023-long,grimmer2024accelerated}
design stepsize schedules (blocks) that can be repeated or composed to achieve accelerated convergence rates. 
These papers construct fixed stepsize schedules for gradient descent that are faster than standard gradient descent once $f(x_0)-f(x_\star)$ is small enough.
Stepsize schedules achieving $f(x_N) - f(x_\star) = o(1/N)$ are then constructed by repeating successively longer stepsize schedules~\cite{grimmer2024accelerated}.
Our approach is similar but directly optimizes a \emph{parametric} block with a parameteric proof of its validity.
Additionally, since our block lengths are fixed independent of the horizon, our approach automatically yields
horizon-independent methods with constant memory bounds.

Our use of auxiliary proof points is related to the constructive strengthening procedure of \citet{rubbens2026constructive}. Their approach derives stronger interpolation conditions for various function and operator classes.
They begin with a base inequality that is implied by the function or operator class on a finite set of points,
instantiate auxiliary points, optimize the placement of the auxiliary points, impose the base inequality at the new points, and then ``project out'' the new points to produce a strengthened inequality that can be imposed directly on the original set of points.
This strengthened inequality can then be reformulated or relaxed into tractable convex constraints.
In our approach, we do not modify the underlying base inequality. Instead, we explicitly track these auxiliary points as part of the nonconvex ADP itself. This sidesteps the challenges of formulating convex relaxations of the strengthened interpolation conditions.

Auxiliary points also play an important role in the convex-concave optimization analyses of~\citet{shugart2025negative,shugart2026negative}. 
For example, \cite{shugart2026negative} imposes additional inequalities stemming from convexity and concavity on a grid of auxiliary iterates.
In our approach, we further optimize these auxiliary points as part of the ADP rather than manually designing them.

\subsection{Notation} 
Let $\cI_n \coloneqq \set{0,1,\dots,n}$ and $\cI_n^\star \coloneqq \set{0,1,\dots,n,\star}$.
Most matrices and vectors will be indexed by $\cI_n$ or $\cI_n^\star$. We will be explicit of the dimensions of a matrix or vector unless otherwise clear from context.
Let $e_i$ denote the $i$th basis vector. Let $\mb1$ denote the all-ones vector.
Let $\cL_{i,j}=(e_i - e_j)(e_i - e_j)^\intercal$ denote the Laplacian of the graph with the single edge $(i,j)$.
Given a square matrix $W$, let $\cL(W)\coloneqq 
\sum_{ij}W_{ij}\cL_{ij}=
\Diag(W\mb1 + W^\intercal\mb1) - W - W^\intercal$ denote the Laplacian on the graph with edge weights $W$.
We say that a matrix $X$ is Laplacian if $X=\cL(W)$ for some nonnegative square matrix $W$. Equivalently, $X$ is Laplacian if is symmetric, has nonpositive off-diagonal entries, and $X\mb 1 = 0$.
Let $\bJ$ denote the cumulative sum matrix. Explicitly, $\bJ$ and $\bJ^{-1}$ are given by
\begin{align*}
    \bJ &= \begin{bmatrix}
    1 & \\
    1 & 1\\
    \vdots  & \vdots & \ddots\\
    1 & 1 & \hdots & 1
    \end{bmatrix}
    \qquad\text{and}\qquad
    \bJ^{-1} = \begin{bmatrix}
    1 &\\
    -1 & 1\\
    & \ddots & \ddots\\
    & & -1 & 1
    \end{bmatrix}.
\end{align*}
For two matrices of compatible shapes, $\ip{A,B}\coloneqq \tr(A^\intercal B)$.

\subsection{Companion notebook}
The Julia notebook \href{\notebookurl}{\texttt{paper\_companion.ipynb}} serves as a reading companion and contains
experiments and symbolic verifications that will be referenced in the paper.
 
\section{Preliminaries}
\label{sec:preliminaries}

\subsection{General \FOO-\LMO{} algorithms}

\begin{algorithm}[hbtp]
\caption{\FOO-\LMO{} template}
\label{alg:fo-lmo}
\textbf{Given}: $y_0 \in C$
\begin{itemize}
    \item Set $x_0 = y_0$
    \item Query $(f_0,g_0) = \FOO(x_0)$
    \item For $i=1,\dots,n$
    \begin{itemize}
        \item Pick some $v_i \in\spann\set{g_0,\dots,g_{i-1}}$
        \item Query $y_i = \texttt{LMO}(v_i)$
        \item Pick some $x_i \in\conv\set{y_0,\dots,y_i}$
        \item Query $(f_i,g_i) = \FOO(x_i)$
    \end{itemize}
    \item Return $x_n$
\end{itemize}
\end{algorithm}

The class of algorithms we consider for solving \eqref{eq:constrained_optimization} are the $n$-step \FOO-\LMO{} algorithms (\cref{alg:fo-lmo}). Such an algorithm performs $n$ iterations, where in each iteration it queries the \LMO{} oracle with a direction $v_i$ in the span of the previous gradients and receives an atom $y_i$, and queries the \FOO{} oracle with a query point in the convex hull of the previous atoms and receives a gradient $g_i$.
This algorithmic template does \emph{not} allow taking combinations of the primal objects $y_i$ and the dual objects $g_i$. This is deliberate and allows our techniques to apply to both Euclidean and intrinsic geometries.
Additionally, the final \FOO{} call 
in \cref{alg:fo-lmo} does not need to be made when implementing this algorithm.
We include it only for the sake of analysis.
Thus, this algorithm performs exactly $n$ \FOO{} calls and $n$ \LMO{} calls.

Inspired by the PEP literature, we will also consider the \emph{fixed-step} \FOO-\LMO{} algorithms, where the \FOO{} query point $x_i$ and the \LMO{} query direction $v_i$ are \emph{fixed} convex/linear combinations of the previous atoms/gradients respectively.
Such an algorithm is parameterized by a pair of matrices $(\bH,\bG)\in \cA_n$, where
\begin{align*}
    \cA_n\coloneqq\set{(\bH,\bG)\in \R^{\cI_n\times\cI_n} \times \R^{\cI_n\times\cI_n} : \begin{array}{l}
    \bH\textup{ lower triangular row-stochastic}\\
    \bG\textup{ strictly lower triangular}
    \end{array}}.
\end{align*}
Recall, a \emph{row-stochastic} matrix is a nonnegative matrix with unit row sums.
The $i$th row of $\bH$ is used to define the $i$th \FOO{} query point and the $i$th row of $\bG$ is used to define the $i$th \LMO{} query direction. Specifically, 
\begin{gather*}
    v_i = \sum_{j=0}^n \bG_{i,j} g_j,\qquad\text{and}\qquad
    x_i = \sum_{j=0}^{n} \bH_{i,j} y_j.
\end{gather*}

This definition agrees with $x_0= y_0$ and defines $v_0 = 0$.
Fix an arbitrary $x_\star=y_\star \in\argmin_{x\in C} f(x)$ and set $g_\star = v_\star = \grad f(x_\star)$.
These conventions are adopted so that $y_i$ is a valid $\texttt{LMO}$ response to $\texttt{LMO}(v_i)$ for all $i\in\cI_n^\star$
and $f_i = f(x_i)$ and $g_i = \grad f(x_i)$ for all $i\in\cI_n^\star$.

\begin{remark}
    \label{rem:scaling}
The trajectory of a fixed-step \FOO-\LMO{} algorithm is scale-invariant:
Suppose $(\bH,\bG)\in\cA_n$ produces the iterates $x_i, y_i$ on some instance $(f,C)$.
Then, for any $\alpha>0$, the atom $y_i$ remains a valid \LMO{} output in the $i$th iteration of $(\bH,\bG)$ applied to $(\alpha f, C)$.
\end{remark}

Introduce the following ``vectors'' indexed by $\cI_n^\star$:
\begin{align*}
        \bf = \begin{bmatrix}
        f_0\\
        \vdots\\
        f_n\\
        f_\star
        \end{bmatrix}
        \qquad
        \bg = \begin{bmatrix}
        g_0\\
        \vdots\\
        g_n\\
        g_\star
        \end{bmatrix}\qquad
        \bx = \begin{bmatrix}
        x_0\\
        \vdots\\
        x_n\\
        x_\star
        \end{bmatrix}\qquad
        \by = \begin{bmatrix}
        y_0\\
        \vdots\\
        y_n\\
        y_\star
        \end{bmatrix}\qquad
        \bv = \begin{bmatrix}
        v_0\\
        \vdots\\
        v_n\\
        v_\star
        \end{bmatrix}
\end{align*}
Here, we interpret the $\bg,\bx,\by,\bv$ as ``column vectors of row vectors''.
The definitions of $x_i,v_i$ for $i\in\cI_n^\star$ are equivalently
\begin{align*}
    \bx&=\tilde\bH\by,
    \quad
    \bv = \tilde\bG\bg
    ,\qquad\text{where}\qquad \tilde\bH\coloneqq \begin{bmatrix}
    \bH\\
    & 1
    \end{bmatrix},\quad
\tilde\bG\coloneqq \begin{bmatrix}
    \bG\\
    & 1
    \end{bmatrix}.
\end{align*}

\subsection{Curvature assumptions}
This paper develops algorithms for instances of \eqref{eq:constrained_optimization} with guarantees depending on a Euclidean curvature bound or a norm-free ``intrinsic'' curvature bound.

\begin{definition}
    \label{def:euclidean_curvature}
An instance $(f,C)$ of \eqref{eq:constrained_optimization} has \emph{Euclidean curvature} bounded by $\kappa = LD^2$ if
$f:\R^d\to\R$ is $L$-smooth with respect to the Euclidean norm and $C$ has diameter at most $D$ with respect to the Euclidean norm for some $L,D\in(0,\infty)$.
\end{definition}

\begin{definition}
    \label{def:intrinsic_curvature}
An instance $(f,C)$ of \eqref{eq:constrained_optimization} has \emph{intrinsic curvature} $\kappa\in(0,\infty)$ if
\begin{align*}
    -f(x) + f(x') + \ip{\grad f(x'), x - x'} + \frac{1}{2\kappa}\left(\sup_{y,y'\in C}\ip{y-y',\grad f(x) - \grad f(x')}\right)^2& \leq 0\quad\forall x,x' \in C.\qedhere
\end{align*}
\end{definition}

To motivate \cref{def:intrinsic_curvature}, suppose 
there exists some norm (Euclidean or otherwise) under which $f:\R^d\to\R$ is $L$-smooth and $C$ has diameter at most $D$.
By smoothness, for any $x,x'\in C$, we have that
\begin{align*}
    -f(x) + f(x') + \ip{\grad f(x'), x - x'} + \frac{1}{2L}\norm{\grad f(x)- \grad f(x')}_*^2& \leq 0.
\end{align*}
On the other hand, for any $y,y' \in C$, the diameter bound gives $\norm{y-y'}\leq D$, so that
\begin{align*}
    -f(x) + f(x') + \ip{\grad f(x'), x - x'} + \frac{1}{2L}\left(\frac{1}{D}\ip{y-y',\grad f(x)-\grad f(x')}\right)^2& \leq 0
\end{align*}
by Cauchy-Schwarz.
We deduce that the intrinsic curvature $\kappa$ is bounded by $(\textup{smoothness}\cdot\textup{diameter}^2)$ measured in \emph{any} norm.
Alternatively, if $C$ is full-dimensional, one can compare \cref{def:intrinsic_curvature} with the following definition of 
$\kappa$-smoothness with respect to the norm whose unit norm ball is $\conv(C-C)$:
\begin{align*}
    -f(x) + f(x') + \ip{\grad f(x'), x - x'} + \frac{1}{2\kappa}\left(\sup_{y,y'\in C}\ip{y-y',\grad f(x) - \grad f(x')}\right)^2& \leq 0\quad\forall x,x' \in \R^d.
\end{align*}

\begin{lemma}
    \label{lem:curvature_scaling}
Fix an instance $(f,C)$ of \eqref{eq:constrained_optimization} and suppose it has Euclidean curvature $\kappa$. Then, the instance $(f/\kappa, C)$ has curvature $1$. The same holds for the intrinsic curvature.
\end{lemma}
\begin{proof}
In the Euclidean setting, if $f$ is $L$-smooth, then $f/\kappa$ is $L/\kappa$ smooth. This proves the first claim.

In the intrinsic setting, note that $\grad (f/\kappa)(x)= \grad f(x)/\kappa$. Thus, for any $x,x',y,y' \in C$,
\begin{align*}
    &-\frac{f(x)}{\kappa} + \frac{f(x')}{\kappa} + \ip{\frac{\grad f(x')}{\kappa}, x - x'} + \frac{1}{2}\ip{y-y',\frac{\grad f(x)}{\kappa} - \frac{\grad f(x')}{\kappa}}^2\\
    &\qquad = \frac{1}{\kappa}\left(-f(x) + f(x') + \ip{\grad f(x'), x - x'} + \frac{1}{2\kappa}\ip{y-y',\grad f(x) - \grad f(x')}^2\right).
\end{align*}
The second line is nonpositive by assumption. We deduce that $(f/\kappa, C)$ has intrinsic curvature $1$.
\end{proof}

The following lemma is immediate to verify.
\begin{lemma}
    \label{lem:subset_curvature}
Fix an instance $(f,C)$ of \eqref{eq:constrained_optimization} and suppose it has Euclidean curvature $\kappa$. Then, for any closed convex $C'\subseteq C$,
the instance $(f, C')$ has curvature $\kappa$. The same holds for the intrinsic curvature.
\end{lemma}

\begin{remark}
\citet{jaggi2013revisiting} proves that the standard Frank--Wolfe algorithm satisfies
$\frac{f_n - f_\star}{\kappa^\textup{Jaggi}} \leq \frac{2}{n+2}$, where
\begin{align*}
    \kappa^\textup{Jaggi}\coloneqq \sup_{\substack{y,y'\in C,\,
    \gamma\in(0,1]\\
    x = y + \gamma(y'-y)}}\frac{2}{\gamma^2}\left(f(x) - f(y) - \ip{\grad f(y), x - y}\right).
\end{align*}
This notion of curvature controls the behavior of $f$ along any line segment in $C$ and is a useful definition for the standard analysis of the standard Frank--Wolfe algorithm, where progress is established within each iteration (so that at any point in the analysis, there is only one line segment to consider).
Our intrinsic curvature definition $\kappa^\textup{Int}$ is stronger in the sense that $\kappa^\textup{Jaggi}\leq \kappa^\textup{Int}$ for any instance of \eqref{eq:constrained_optimization}.
The benefit to using $\kappa^\textup{Int}$ is that it allows us to compare gradients and first-order information \emph{across iterations}.
Both $\kappa^\textup{Jaggi}$ and $\kappa^\textup{Int}$ are affine-invariant and norm-free.
\end{remark}

 \section{Small-Gap PEP for Euclidean \FOO-\LMO{} Algorithms}
\label{sec:euclidean}

We begin by writing down a gap-constrained PEP for instances with bounded Euclidean curvature.
We will then convexify a restricted version of the corresponding gap-constrained ADP. Using this convexified problem, we will then optimize the small-gap behavior of a parametric block algorithm.

\subsection{Gap-constrained worst-case behavior}

For a fixed algorithm $(\bH,\bG)\in\cA_n$, Euclidean curvature $\kappa>0$, and initial (normalized) gap $\delta\in(0,\infty]$, define the \emph{gap-constrained} PEP
\begin{align*}
    p_\delta^\textup{Euc}(\bH,\bG)\coloneqq \sup_{(f,C),y_0}\set{\frac{f_n - f_\star}{\kappa}:\, \begin{array}{l}
    y_0\in C\\
    \frac{f_0 - f_\star}{\kappa}\leq \delta
    \end{array}}.
\end{align*}
This optimization problem is over instances $(f,C)$ with Euclidean curvature bounded by $\kappa$ and initial iterates $y_0\in C$. This recovers the standard setting of the Frank--Wolfe guarantee when $\delta = +\infty$.

By \cref{rem:scaling,lem:curvature_scaling}, we may assume $\kappa = 1$ without loss of generality.
Additionally, since a fixed-step algorithm $(\bH,\bG)$ is automatically scale ``equivariant'' (that is, rescaling the space $\R^d$ simply rescales the trajectory without affecting the Euclidean curvature bound or the observed suboptimality gaps), we may without loss of generality optimize over $1$-smooth convex functions $f$ and unit diameter convex sets $C$.

Now, consider any feasible solution $(f,C)$ and $y_0$. We can replace $C$ with $\conv\set{y_i}_{i\in\cI_n^\star}$ to get another feasible solution with the same objective value. Indeed, the exact same \FOO{} responses and \LMO{} responses are still valid at each iteration, $y_0$ is still a valid initializer, and $y_\star$ is still optimal. 

We make all of these changes below and expand the algorithm dynamics
\begin{align*}
    p_\delta^\textup{Euc}(\bH,\bG) = \sup_{\substack{\bf,\by,\bg,\bx,\bv\\
    f:\R^d\to\R}}\set{f_n - f_\star:\, \begin{array}{l}
    f\textup{ is $1$-smooth and convex}\\
    f_i = f(x_i),\, g_i = \grad f(x_i)\qquad\forall i\in\cI_n^\star\\
    \norm{y_i - y_j}\leq 1,\qquad\forall i,j\in\cI_n^\star\\
    \bx = \tilde\bH \by,\, \bv = \tilde\bG \bg\\
    \ip{y_i - y_j, v_i} \leq 0,\qquad \forall i,j\in \cI_n^\star\\
    f_0 - f_\star \leq \delta
    \end{array}}.
\end{align*}
The fifth constraint deserves additional attention. For $i=0$, this constraint is automatically satisfied by our definition $v_0 = 0$. For $i=1,\dots,n$, this constraint states that $y_i$ is a valid response to $\LMO(v_i)$ on the convex set $\conv\set{y_j}_{j\in\cI_n^\star}$. Finally, for $i=\star$, this constraint encodes the first-order optimality conditions of $x_\star$ by our definitions $v_\star = g_\star$ and $x_\star = y_\star$.

The following lemma states exact interpolation conditions for smooth convex functions in the Euclidean norm.
\begin{lemma}[{\cite{taylor2017interpolation}}]
\label{lem:euclidean_interpolation}
Fix a set of trajectory data $\set{(x_i,f_i,g_i)}_{i\in\cI_n^\star}$. There exists a $1$-smooth convex function $f:\R^d\to\R$ in the Euclidean norm satisfying $f(x_i) = f_i$ and $\grad f(x_i) = g_i$ if and only if
\begin{align*}
    -f_i + f_j + \ip{g_j, x_i - x_j} + \frac{1}{2}\norm{g_i - g_j}^2 \leq 0\quad\forall i,j\in\cI_n^\star.
\end{align*}
\end{lemma}

Applying \cref{lem:euclidean_interpolation} to project out $f$ and substituting out  $\bx = \tilde\bH \by$ and $\bv = \tilde\bG \bg$ gives:
\begin{align*}
p_\delta^\textup{Euc}(\bH,\bG)
&=\sup_{\bf,\by,\bg}\set{f_n - f_\star:\, \begin{array}{l}
    \ip{\bf,e_j - e_i} + 
    \ip{\bg\by^\intercal, e_j(e_i - e_j)^\intercal\tilde\bH} + \frac{1}{2} \ip{\bg\bg^\intercal,\cL_{i,j}} \leq 0\quad\forall i,j\in\cI_n^\star\\
    \frac{1}{2}\ip{\by\by^\intercal,\cL_{i,j}}\leq \frac{1}{2}\qquad\forall i,j\in\cI_n^\star\\
    \ip{\bg\by^\intercal, \tilde\bG^\intercal e_i(e_i - e_j)^\intercal}\leq 0 \quad i,j\in\cI_n^\star\\
    f_0 - f_\star \leq \delta
    \end{array}}.
\end{align*}

Following the standard PEP route, we next relax this problem by replacing the Gram matrix $[\bg;\by][\bg;\by]^\intercal$
with an arbitrary PSD matrix $Z$. Thus, $p_\delta^\textup{Euc}(\bH,\bG)$ is bounded above by
\begin{align}
    \label{eq:primal_fixed_H_G}
    &\sup_{\bf,Z}\set{f_n - f_\star:\, \begin{array}{l}
    Z = \begin{bmatrix}
    Z_{1,1} & Z_{1,2}\\
    Z_{1,2}^\intercal & Z_{2,2}
    \end{bmatrix}\succeq 0\\
    \ip{\bf,e_j - e_i} + 
    \ip{Z_{1,2}, e_j(e_i - e_j)^\intercal\tilde\bH} + \frac{1}{2} \ip{Z_{1,1},(e_i-e_j)(e_i-e_j)^\intercal} \leq 0\quad\forall i,j\in\cI_n^\star\\
    \frac{1}{2}\ip{Z_{2,2},(e_i -e_j)(e_i-e_j)^\intercal}\leq \frac{1}{2}\qquad\forall i,j\in\cI_n^\star\\
    \ip{Z_{1,2}, \tilde\bG^\intercal e_i(e_i - e_j)^\intercal}\leq 0 \quad i,j\in\cI_n^\star\\
    f_0-f_\star\leq \delta
    \end{array}}.
\end{align}

The following lemma bounds $p_\delta^\textup{Euc}(\bH,\bG)$ by the SDP dual of \eqref{eq:primal_fixed_H_G}. Its proof 
is deferred to \cref{sec:deferred}.

\begin{lemma}
    \label{lem:dual_sdp}
Fix $\delta\in(0,\infty]$ and let $(\bH,\bG)\in\cA_n$.
Then, $p_\delta^\textup{Euc}(\bH,\bG)\leq \bar p_\delta^\textup{Euc}(\bH,\bG)$ where
\begin{align}
    \label{eq:dual_sdp}
    \bar p_\delta^\textup{Euc}(\bH,\bG) \coloneqq  
    \inf_{(\alpha, \Lambda,\Phi,\Psi,X)\in \cC_{\delta}^\textup{Euc}}\set{\frac{\mb1^\intercal\Phi\mb 1}{2} + \alpha \delta:\, 
    X = \Lambda^\intercal\tilde\bH - \tilde\bG^\intercal\Psi
},
\end{align}
and
\begin{align*}
    \cC_\delta^\textup{Euc} \coloneqq \set{(\alpha,\Lambda,\Phi,\Psi,X):\, \begin{array}{l}
    \alpha\geq 0\\
    \Lambda,\,\Psi\in\R^{\cI_n^\star\times\cI_n^\star}\text{ have nonnegative off-diagonal entries}\\
    \Phi\in\R^{\cI_n^\star\times\cI_n^\star}\text { is nonnegative symmetric}\\
    \Lambda^\intercal \mb1= \Psi\mb1 = 0\\
    \alpha(e_0-e_\star) - \Lambda\mb 1 = e_n - e_\star\\
    \begin{bmatrix}
    \cL(\Lambda) & X\\
    X^\intercal & \cL(\Phi)
    \end{bmatrix}\succeq 0
    \end{array}}.
\end{align*}
When $\delta= +\infty$, we fix $\alpha =0$.
\end{lemma}

\subsection{Convexifying the restricted algorithm design problem}

Minimizing the bound $\bar p_\delta^\textup{Euc}(\bH,\bG)$ over $(\bH,\bG)\in\cA_n$ gives the following gap-constrained ADP
\begin{align}
    \label{eq:algorithm_design}
    \inf_{\substack{
    (\bH,\bG)\in\cA_n\\    
    (\alpha, \Lambda,\Phi,\Psi,X)\in \cC_{\delta}^\textup{Euc}}}\set{\frac{\mb1^\intercal\Phi\mb 1}{2} + \alpha \delta:\, 
    X = \Lambda^\intercal\tilde\bH - \tilde\bG^\intercal\Psi
    }.
\end{align}
This problem is nonconvex because of the bilinear constraint.
Based on extensive numerical experiments,
we conjecture the following optimal support structure (see \nbref{Experiment~1}).
\begin{conjecture}
    \label{conj}
For any $n\geq 1$ and $\delta\in(0,\infty]$,
\eqref{eq:algorithm_design} has an optimal solution with $(\alpha,\Lambda,\Phi,\Psi, X)\in \bar\cC_{\delta}^\textup{Euc}$ where
\begin{align*}
    \bar\cC_{\delta}^\textup{Euc}\coloneqq \set{(\alpha,\Lambda,\Phi,\Psi,X)\in \cC_{\delta}^\textup{Euc} : \,
    \begin{array}{l}
    \textup{supp}(\Lambda)\subseteq 
    \set{(0,0)}\cup\bigcup_{i=1}^n \set{(i-1,i),(i,i)}\cup \set{(\star, i):\, i\in \cI_n}\\
     \Psi \text{ is upper triangular}\\
    X_{i,\star} = 0\quad \forall i\in \cI_n^\star
    \end{array}
    }.
\end{align*}
\end{conjecture}

We now replace the certificate domain $\cC_\delta^\textup{Euc}$ with the restricted domain from \cref{conj}. This gives the following \emph{restricted} ADP:
\begin{align}
    \label{eq:restricted_algorithm_design}
    \inf_{\substack{
    (\bH,\bG)\in\cA_n\\    
    (\alpha, \Lambda,\Phi,\Psi,X)\in \bar\cC_\delta^\textup{Euc}}}\set{\frac{\mb1^\intercal\Phi\mb 1}{2} + \alpha \delta:\, 
    X = \Lambda^\intercal\tilde\bH - \tilde\bG^\intercal\Psi
    }.
\end{align}
Under \cref{conj}, we have $\eqref{eq:algorithm_design}=\eqref{eq:restricted_algorithm_design}$. However, even if \cref{conj} is false, any feasible solution to \eqref{eq:restricted_algorithm_design} still provides a valid algorithm $(\bH,\bG)$ and certificate $(\alpha, \Lambda, \Phi, \Psi, X)$ of its performance.
More importantly, this restricted problem can be convexified.

\begin{theorem}
    \label{thm:convexification}
Fix $\delta\in(0,\infty]$ and $n\geq 1$ and consider the \emph{convexified ADP}:
\begin{align}
    \label{eq:convexified_algorithm_design}
    \inf_{\substack{\alpha\in\R,\, \lambda\in\R^{\cI_n}\\
    \bH_\lambda, Y\in\R^{\cI_n\times \cI_n}\\
    \bL\in \R^{\cI_n\times \cI_n}}}\set{\frac{\tr(\bL)}{4} + \alpha \delta :\, \begin{array}{l}
    \bH_\lambda \text{ nonnegative lower triangular}\\
    \bH_\lambda \mb 1 = \bJ \lambda\\
    Y \text{ strictly upper triangular}\\
    \alpha\geq 0\\
    \mb1^\intercal \lambda = 1\\
    \lambda - \alpha e_0 = Y\mb 1 \geq 0\\
\bL\text { is Laplacian}\\
    \begin{bmatrix}
    \cL(\Lambda) & \mathbf{C}\\
    \mathbf{C}^\intercal& \bL
    \end{bmatrix}\succeq 0
    \end{array}},
\end{align}
where the quantities $\Lambda,\, \mathbf{C}$ are defined as
\begin{gather*}
    \Lambda\coloneqq \begin{bmatrix}
    -\Diag(\bJ \lambda)\bJ^{-\intercal} + \alpha e_0e_0^\intercal & 0\\
    \lambda^\intercal - \alpha e_0^\intercal& 0
    \end{bmatrix}\in \R^{\cI_n^\star\times \cI_n^\star},\qquad\quad
    \mathbf{C} \coloneqq \begin{bmatrix}
    -\bJ^{-1}\bH_\lambda + \alpha e_0e_0^\intercal + Y\\
    0
    \end{bmatrix}\in \R^{\cI_n^\star\times \cI_n}.
\end{gather*}
Given any feasible solution to \eqref{eq:convexified_algorithm_design} or \eqref{eq:restricted_algorithm_design}, there exists a feasible solution for the other problem with the same objective value or better.
\end{theorem}

Before we prove \cref{thm:convexification}, we first record a useful lemma regarding the feasible $\Lambda$ and $\Psi$ in \eqref{eq:restricted_algorithm_design}. Its proof is deferred to \cref{sec:deferred}.

\begin{lemma}
    \label{lem:Lambda_parameterization}
Let $\Lambda\in\R^{\cI_n^\star\times \cI_n^\star}$ and $\alpha\geq 0$. Then, $\Lambda$ has nonnegative off-diagonal entries, $\Lambda^\intercal\mb1 = 0$, 
$\alpha(e_0 - e_\star) - \Lambda\mb 1 = e_n - e_\star$,
and $\Lambda$ has the sparsity pattern in \cref{conj} if and only if $\Lambda$ can be written as
\begin{align}
    \label{eq:Lambda_parameterization}
    \Lambda = \begin{bmatrix}
    -\Diag(\bJ \lambda)\bJ^{-\intercal} + \alpha e_0e_0^\intercal & 0\\
    \lambda^\intercal - \alpha e_0^\intercal& 0
    \end{bmatrix}
\end{align}
for some $\lambda\in\R^{\cI_n}$ with $\lambda\geq\alpha e_0$ and $\mb1^\intercal \lambda = 1$.
\end{lemma}

\begin{proof}[Proof of \cref{thm:convexification}]
First, suppose $(\bH,\bG)$, $(\alpha, \Lambda, \Phi, \Psi, X)$ is feasible in \eqref{eq:restricted_algorithm_design}.
By \cref{lem:Lambda_parameterization}, $\Lambda$ can be written in the form \eqref{eq:Lambda_parameterization} for some $\lambda\in\R^{\cI_N}$ satisfying $\lambda\geq \alpha e_0$ and $\mb1^\intercal \lambda = 1$. Set $\bH_\lambda \coloneqq \Diag(\bJ \lambda)\bH$ and note that $\bH_\lambda$ is nonnegative lower triangular with
\begin{align*}
    \bH_\lambda \mb 1 = \Diag(\bJ \lambda) \bH \mb1 = \bJ \lambda.
\end{align*}
Furthermore,
\begin{align*}
    \Lambda^\intercal\tilde\bH &= \begin{bmatrix}
    -\bJ^{-1}\Diag(\bJ \lambda) + \alpha e_0e_0^\intercal & \lambda - \alpha e_0\\
    0 & 0
    \end{bmatrix}\begin{bmatrix}
    \bH \\
    & 1
    \end{bmatrix}= \begin{bmatrix}
    -\bJ^{-1}\Diag(\bJ \lambda)\bH + \alpha e_0e_0^\intercal & \lambda-\alpha e_0\\
    0 & 0
    \end{bmatrix}.
\end{align*}

Next, block decompose $\Psi$ according to the partition $\cI_n^\star = \cI_n\cup\set{\star}$. Let $\Gamma$ denote the top-left block. Then, because $\Psi$ is upper triangular and $\Psi\mb1 = 0$, we have that
\begin{align*}
    \Psi &= \begin{bmatrix}
    \Gamma & -\Gamma\mb 1\\
    0 & 0
    \end{bmatrix}
\end{align*}
where $\Gamma$ is upper triangular. Set $Y = -G^\intercal \Gamma$. This is the product of a strictly upper triangular matrix and an upper triangular matrix so is strictly upper triangular. Then,
\begin{align*}
    \tilde G^\intercal\Psi &= \begin{bmatrix}
    G^\intercal\\
    & 1
    \end{bmatrix} \begin{bmatrix}
    \Gamma & -\Gamma \mb1\\
    0 & 0
    \end{bmatrix} = \begin{bmatrix}
    -Y & Y\mb1\\
    0 & 0
    \end{bmatrix}.
\end{align*}
By assumption $X_{i,\star}= 0$ for all $i\in \cI_n^\star$ and $X = \Lambda^\intercal \tilde\bH - \tilde \bG^\intercal \Psi$. We deduce that $Y\mb1 = \lambda - \alpha e_0$.
Thus, the PSD constraint in \eqref{eq:convexified_algorithm_design} is
\begin{align}
    \label{eq:slack_psd_1}
    \begin{bmatrix}
    \cL(\Lambda) & \begin{bmatrix}
    \mathbf{C}& 0
    \end{bmatrix}\\
    \begin{bmatrix}
    \mathbf{C}^\intercal\\
    0
    \end{bmatrix} & \cL(\Phi)
    \end{bmatrix}\succeq 0.
\end{align}

Let $\bL$ denote the Schur complement of $\cL(\Phi)$ with respect to its final index. Since the Schur complement of a Laplacian matrix is a Laplacian matrix, we deduce that $\bL$ is Laplacian. Furthermore,
\begin{align*}
    \begin{bmatrix}
    \cL(\Lambda) & \mathbf{C}\\
    \mathbf{C}^\intercal & \bL
    \end{bmatrix}
\end{align*}
is the Schur complement of \eqref{eq:slack_psd_1} on its last coordinate and is thus also PSD.

Finally,
\begin{align*}
    \tr(\bL) \leq \tr(\cL(\Phi)) = 2(\mb1^\intercal\Phi\mb1 - \tr(\Phi))\leq 2\cdot \mb1^\intercal\Phi\mb1.
\end{align*}

We deduce that $(\alpha, \lambda, \bH_\lambda, Y, \bL)$ is feasible in \eqref{eq:convexified_algorithm_design} with equal or better objective value.

In the reverse direction, suppose $(\alpha, \lambda, \bH_\lambda, Y, \bL)$ is feasible in \eqref{eq:convexified_algorithm_design}.
Define $\Lambda$ according to \eqref{eq:Lambda_parameterization}.
By \cref{lem:Lambda_parameterization}, $\Lambda$ satisfies the linear constraints in \eqref{eq:restricted_algorithm_design}.
Next, we define $\bH$. For $i\in\cI_n$, if $(\bJ \lambda)_i >0$, then set the $i$th row of $\bH$ to be the $i$th row of $\bH_\lambda$ divided by $(\bJ \lambda)_i$. On the other hand if $(\bJ \lambda)_i = 0$, then set the $i$th row of $\bH$ to be $e_0^\intercal$. Then $\bH$ is lower triangular row-stochastic and satisfies $\Diag(\bJ \lambda)\bH = \bH_\lambda$.
Next, let $\Gamma$ be an arbitrary invertible upper triangular matrix with nonnegative off-diagonal entries and nonpositive row sums (e.g., $\Gamma = -I$ is one option). Set
\begin{align*}
    G = -(Y\Gamma^{-1})^\intercal \qquad\text{and}\qquad
    \Psi = \begin{bmatrix}
    \Gamma & -\Gamma \mb 1\\
    0 & 0
    \end{bmatrix}.
\end{align*}
Then, $G$ is strictly lower triangular and $\Psi$ is upper triangular, with nonnegative off diagonal entries, and zero row sums.
Set $X=\Lambda^\intercal\tilde\bH - \tilde\bG^\intercal \Psi$. By construction
\begin{align*}
    X &= 
    \begin{bmatrix}
    -\bJ^{-1}\Diag(\bJ \lambda) + \alpha e_0e_0^\intercal & \lambda - \alpha e_0\\
    0 & 0
    \end{bmatrix}\begin{bmatrix}
    \bH &\\
    & 1
    \end{bmatrix} - \begin{bmatrix}
    - Y \Gamma^{-1} & \\
     & 1
    \end{bmatrix}\begin{bmatrix}
    \Gamma & -\Gamma \mb1\\
    0 & 0
    \end{bmatrix}\\
    &=     
\begin{bmatrix}
- \bJ^{-1}\bH_\lambda + \alpha e_0e_0^\intercal & \lambda - \alpha e_0\\
0 & 0
\end{bmatrix} - \begin{bmatrix}
-Y & Y\mb 1\\
0 & 0
\end{bmatrix}\\
&=     \begin{bmatrix}
    \mathbf{C} & 0
    \end{bmatrix}.
\end{align*}

Finally, since $\bL$ is Laplacian, there exists a nonnegative symmetric $\Phi\in \R^{\cI_n\times \cI_n}$ so that $\bL = \cL(\Phi)$. Extend $\Phi$ to $\R^{\cI_n^\star\times \cI_n^\star}$ by appending a zero row and column. Then,
\begin{align*}
    \begin{bmatrix}
    \cL(\Lambda)& X\\
    X^\intercal & \cL(\Phi)
    \end{bmatrix} = \begin{bmatrix}
    \cL(\Lambda) & \mathbf{C} & 0\\
    \mathbf{C}^\intercal & \bL & 0\\
    0 & 0 & 0
    \end{bmatrix}.
\end{align*}
We may set $\Phi$ to have zero diagonal without loss of generality, in which case $\mb1^\intercal\Phi\mb1= \tr(\bL)/2$.
We conclude that $(\bH,\bG,\alpha,\Lambda,\Phi,\Psi,X)$ is feasible in \eqref{eq:restricted_algorithm_design} with the same objective value.
\end{proof}

In \cite{weibel2026optimized}, the authors use PEP to design algorithms for online Frank--Wolfe. Their ADP similarly involves a $\Psi$ variable and the bilinear term $\tilde\bG^\intercal\Psi$. In that setting too, \citet{weibel2026optimized} observe that in numerically optimal solutions, $\Psi$ has upper triangular support, allowing the $\tilde\bG^\intercal\Psi$ term to be convexified.
In that setting, the loss functions are linear without loss of generality so there is no analogue of our $\Lambda$ variable in their ADP.

\begin{remark}
The standard finite-horizon approach to PEP-based algorithm design would search for an analytic description of the optimal solution to \eqref{eq:algorithm_design} (with $\delta=+\infty$) for successively larger $n$, with the hopes of extending it to general $n$.
This process is greatly expedited if one can find the right analytic structure allowing the restricted ADP to be convexified. This is exactly the situation we have here.
Thus, almost everything one might hope for from the standard methodology holds.
Nevertheless, the algorithms 
discovered by solving \eqref{eq:convexified_algorithm_design} with $\delta=+\infty$
are impractical: they are horizon dependent, require growing memory to implement and do not appear to admit a simple analytic description. 
See \nbref{Experiments~2.1, 2.2, and~2.3}.
This mismatch motivates the small-gap algorithm design idea developed in the remainder of this section.
\end{remark}

\subsection{Small-gap algorithm design in the Euclidean geometry}

We now use the convexified ADP \eqref{eq:convexified_algorithm_design} to design a repeatable $n$-step block.
Suppose we have a parameterized algorithm $(\bH(\delta), \bG(\delta))$ for all $\delta>0$ small enough together with a certificate parameterized by $\delta$ with $p_\delta^\textup{Euc}(\bH(\delta),\bG(\delta))$ bounded by
\begin{align*}
    \rho(\delta) = \delta - c\delta^2 + O(\delta^3).
\end{align*} 
Then, repeated application of this block yields an algorithm whose asymptotic behavior depends only on $c$. The following lemma formalizes this and applies to both the Euclidean and intrinsic geometries.

\begin{lemma}
\label{lem:block_composition}
Fix $n\geq 1$. Suppose that, for every $\delta\in (0,\bar\delta]$ an $n$-step algorithm $(\bH(\delta),\bG(\delta))\in \cA_n$ satisfies
\begin{align*}
    p_\delta^\textup{Euc}(\bH(\delta),\bG(\delta)) \leq 
    \rho(\delta) = \delta - c\delta^2 + O(\delta^3),\qquad c>0.
\end{align*}
Then, there exists $n_0\geq 1$ so that the following algorithm is well-defined. Given any $(f,C)$ and any $y_0\in C$, run $n_0\geq1$ iterations of the standard Frank--Wolfe method to produce $x_{n_0}$ and set $\delta_0\coloneqq\frac{2}{n_0+2}$.
Let $z_0 = x_{n_0}$.
For $b= 0,1,\dots$, initialize $(\bH(\delta_b), \bG(\delta_b))$ at $z_b$ and denote its output $z_{b+1}$. Set $\delta_{b+1} = \rho(\delta_b)$. 
This algorithm is parameter-free and horizon-independent and guarantees $f(z_b) - f_\star \leq \kappa \delta_b$ at the end of every block, where $\kappa$ is the Euclidean curvature of the instance. 
As the number of blocks $b\to\infty$, this bound is
\begin{align*}
    \frac{f(z_b) - f_\star}{\kappa}
\leq
    \frac{n/c}{N} + o\left(\frac{1}{N}\right),
\end{align*}
where $N= n_0 + bn$ is the total number of iterations.
The same result holds verbatim for intrinsic curvature.
\end{lemma}
\begin{proof}
Choose $n_0\geq 1$ large enough so that
$\delta_0\coloneqq \frac{2}{n_0+2}$ satisfies
$\delta_0\in (0,\bar \delta]$ and 
the sequence $\delta_{b+1} = \rho(\delta_b)$ is a decreasing sequence converging to zero. This is always possible, e.g., by picking $\bar\delta$ so that $\rho(\delta)\leq \delta - c\delta^2/2$ for all $\delta \in (0,\bar\delta]$.

The standard Frank--Wolfe guarantee~\cite{jaggi2013revisiting} supplies
$f(z_0) - f_\star \leq \frac{2\kappa}{n_0 +2}=\kappa\delta_0,$
where $\kappa$ is a bound on either the Intrinsic curvature or the Euclidean curvature.
Induction then gives $f(z_b) - f_\star \leq \kappa \delta_b$ for every $b\geq 0$.

Note that
\begin{align*}
    \frac{1}{\delta_{b+1}} - \frac{1}{\delta_b} = \frac{\delta_b - \delta_{b+1}}{\delta_b\delta_{b+1}} = \frac{c\delta_b^2 - O(\delta_b^3)}{\delta_b^2 + O(\delta_b^3)} = c + o(1).
\end{align*}
Telescoping this summation gives $\frac{1}{\delta_b} = bc + o(b)$ or equivalently $\delta_b = \frac{1}{bc} + o\left(\frac{1}{b}\right)$.
The final bound writes $N = n_0 + bn$ and notes that $n,n_0$ are constant as $b\to\infty$.
\end{proof}

Thus, the \emph{small-gap} ADP will maximize the second-order coefficient $c$ rather than the value of $\rho(\delta)$ for any fixed $\delta$. The design variables are now the \emph{parameteric} solutions $\alpha(\delta), \lambda(\delta), \bH_\lambda(\delta), Y(\delta), \bL(\delta)$.

At $\delta= 0$, the natural limiting algorithm is the trivial algorithm
\begin{align*}
    y_0 = x_0 = x_1 = x_2 = \dots = x_n.
\end{align*}
In the variables of the convexified ADP, this corresponds to
\begin{align}
    \label{eq:zero_gap}
    \bH_\lambda(0) = \mb 1e_0^\intercal,\quad
    \alpha(0) = 1,\quad
    \lambda(0) = e_0,\quad
    Y(0) = 0,\quad
    \bL(0) = 0.
\end{align}

This motivates searching for a parameterized solution of \eqref{eq:convexified_algorithm_design} of the form
\begin{align}
    \label{eq:euclidean_sg_parameterization}
\begin{gathered}
    \bH_\lambda(\delta) = \mb 1e_0^\intercal + \delta \bH_\lambda^{(1)},\qquad
    \alpha(\delta) = 1 + \delta \alpha^{(1)} ,\qquad
    \lambda(\delta) = e_0 + \delta \lambda^{(1)},\\
    Y(\delta) = \delta Y^{1},\qquad
\bL(\delta) = \delta^2 \bL^{(2)} + \delta^3 \bL^{(3)}.
\end{gathered}
\end{align}
Here, the form of $\bL(\delta)$ is motivated by the fact that we want $\delta-\rho(\delta) = O(\delta^2)$.
Since $\alpha(\delta) = 1 - O(\delta)$, this requires $\tr(\bL(\delta))=O(\delta^2)$. Combined with the requirement that $\bL(\delta)\succeq 0$ for all $\delta>0$ small enough, this forces $\bL(\delta)= O(\delta^2)$.

The following proposition describes the small-gap ADP.
\begin{proposition}
    \label{prop:small_gap_ADP}
Let $n\geq 1$
and consider the problem
\begin{align}
    \label{eq:convexified_small_gap}
    \min_{\substack{\bH_\lambda^{(1)}, \lambda^{(1)}, \alpha^{(1)}\\
    Y^{(1)},\bL^{(2)}}}\set{\frac{\tr(\bL^{(2)})}{4} + \alpha^{(1)}:\, \begin{array}{l}
        \bH_\lambda^{(1)} \textup{ lower triangular}\\
        (\bH_\lambda^{(1)})_{i,j}\geq 0\qquad\forall j\geq 1\\
        \bH_\lambda^{(1)}\mb 1 = \bJ \lambda^{(1)}\\
        Y^{(1)}\textup{ strictly upper triangular}\\
        Y^{(1)}\mb1 = \lambda^{(1)} -\alpha^{(1)}e_0\geq 0\\
        \mb1^\intercal \lambda^{(1)} = 0\\
        \bL^{(2)}\textup{ Laplacian}\\
        \begin{bmatrix}
    \cL(\Lambda^{(0)}_{1,1}) & \mathbf{C}^{(1)}\\
    \mathbf{C}^{(1)\intercal} & \bL^{(2)}
    \end{bmatrix}\succeq 0
    \end{array}},
\end{align}
where $\mathbf{C}^{(1)}\coloneqq -\bJ^{-1}\bH_\lambda^{(1)} + \alpha^{(1)}e_0 e_0^\intercal + Y^{(1)}$ and $\Lambda_{1,1}^{(0)} \coloneqq -\bJ^{-\intercal}+ e_0 e_0^\intercal$.
For any feasible solution to \eqref{eq:convexified_small_gap} with objective value $-c$, there exists $\bL^{(3)}$ and $\bar\delta>0$ so that the parametric solution \eqref{eq:euclidean_sg_parameterization}
is feasible to \eqref{eq:convexified_algorithm_design} for all $\delta \in(0,\bar\delta]$ with objective value
\begin{align*}
    \delta - c\delta^2 + O(\delta^3).
\end{align*}
\end{proposition}
\begin{proof}
Let $(\bH_\lambda^{(1)}, \lambda^{(1)},\alpha^{(1)},Y^{(1)},\bL^{(2)})$ be feasible in \eqref{eq:convexified_small_gap}.
Let $\bL_K$ denote the Laplacian on the complete graph on vertices $\cI_n$. We will pick $\bL^{(3)} = \tau \bL_K$ for some $\tau >0$.
It is straightforward to check that \eqref{eq:euclidean_sg_parameterization}
satisfies the first seven constraints of \eqref{eq:convexified_algorithm_design} for all $\delta>0$ small enough.
Furthermore, the objective value of \eqref{eq:euclidean_sg_parameterization}
in \eqref{eq:convexified_algorithm_design} is
\begin{align*}
    \frac{\tr(\bL(\delta))}{4} + \alpha(\delta)\delta = 
    \delta + \delta^2\left(\frac{\tr(\bL^{(2)})}{4} + \alpha^{(1)}\right) + O(\delta^3) = \delta - c\delta^2 + O(\delta^3).
\end{align*}

It remains to check that we can pick $\tau >0$ so that the PSD constraint in \eqref{eq:convexified_algorithm_design} holds for all $\delta>0$ small enough.
Expanding the definition of $\Lambda,\,\mathbf{C}$ in \eqref{eq:convexified_algorithm_design} gives
\begin{gather*}
    \Lambda(\delta)\coloneqq \begin{bmatrix}
    -\Diag(\bJ \lambda(\delta))\bJ^{-\intercal} + \alpha(\delta) e_0e_0^\intercal & 0\\
    (\lambda(\delta))^\intercal - \alpha(\delta) e_0^\intercal& 0
    \end{bmatrix} = 
    \begin{bmatrix}
    -\bJ^{-\intercal} + e_0e_0^\intercal & 0\\
    0& 0
    \end{bmatrix} +\delta
    \begin{bmatrix}
    -\Diag(\bJ \lambda^{(1)})\bJ^{-\intercal} + \alpha^{(1)} e_0e_0^\intercal & 0\\
    (\lambda^{(1)}-\alpha^{(1)}e_0)^\intercal& 0
    \end{bmatrix},\\
    \mathbf{C}(\delta) \coloneqq \begin{bmatrix}
    -\bJ^{-1}\bH_\lambda(\delta) + \alpha(\delta) e_0e_0^\intercal + Y(\delta)\\
    0
    \end{bmatrix}= 
\delta \begin{bmatrix}
    \mathbf{C}^{(1)}\\
    0
    \end{bmatrix}.
\end{gather*}
To simplify the remainder of the proof, set
$w \coloneqq \lambda^{(1)} -\alpha^{(1)}e_0$,
\, $\Lambda_{1,1}^{(0)}= -\bJ^{-\intercal} + e_0e_0^\intercal$, and $\Lambda_{1,1}^{(1)}=-\Diag(\bJ \lambda^{(1)})\bJ^{-\intercal} + \alpha^{(1)} e_0e_0^\intercal$
so that the $\Lambda(\delta)$ is equivalently
\begin{align*}
    \Lambda(\delta)
    &= \begin{bmatrix}
    \Lambda_{1,1}^{(0)} & 0\\
    0 & 0
    \end{bmatrix} + \delta \begin{bmatrix}
    \Lambda_{1,1}^{(1)} & 0\\
    w^\intercal & 0
    \end{bmatrix}.
\end{align*}

Our goal is to show that, for some $\tau>0$, that the following matrix is PSD for all $\delta>0$ small enough.
\begin{align}
    \label{eq:psd_constraint}
    \begin{bmatrix}
    \cL(\Lambda(\delta)) & \bC(\delta)\\
    \bC(\delta)^\intercal & \bL(\delta)
    \end{bmatrix}=
    \begin{bmatrix}
    \cL(\Lambda_{1,1}^{(0)}) + \delta \cL(\Lambda_{1,1}^{(1)}) + \delta \Diag(w)& -\delta w& \delta \bC^{(1)}\\
    -\delta w^\intercal & \delta\mb1^\intercal w& 0\\
    \delta\bC^{(1)\intercal} & 0 & \delta^2 \bL^{(2)} + \tau \delta^3\bL_K
    \end{bmatrix}.
\end{align}
Here, the expression on the right block decomposes the original matrix according to the indices $(\cI_n,\star,\cI_n)$.
Rescaling the third block by $\delta$ and taking the Schur complement with respect to the $\star$ coordinate (note that $w\geq 0$ so that either $\mb1^\intercal w>0$ or the entire row and column are zero) gives the block matrix:
\begin{align}
    \label{eq:block_matrix}
    \begin{bmatrix}
    \cL(\Lambda_{1,1}^{(0)}) + \delta \left[\cL(\Lambda_{1,1}^{(1)}) + \Diag(w) - \frac{1}{\mb1^\intercal w}ww^\intercal\right]& \bC^{(1)}\\
    \bC^{(1)\intercal} & \bL^{(2)} + \tau \delta\bL_K
    \end{bmatrix}.
\end{align}
Interpret $ww^\intercal/\mb1^\intercal w = 0$ when $w = 0$.
Since $w\geq 0$, we have that \eqref{eq:psd_constraint} is PSD if and only if \eqref{eq:block_matrix} is PSD.

Let $\cE$ denote the square-bracketed term and note that $\cE\mb1 = 0$. 
Since $\cL(\Lambda^{(0)}_{1,1})$ is the Laplacian of the path graph, it is PSD with kernel $\mb1$. In particular, for all $\delta>0$ small enough,
$\cL(\Lambda^{(0)}_{1,1}) + \delta \cE$ is also PSD with kernel $\mb1$.
Thus, the error in the pseudo-inverse is $O(\delta)$:
\begin{align*}
    (\cL(\Lambda^{(0)}_{1,1})+ \delta \cE)^{\dagger} - (\cL(\Lambda^{(0)}_{1,1}))^{\dagger} = O(\delta).
\end{align*}
We can thus pick $\tau>0$ large enough so that
\begin{align*}
    \delta\tau \bL_K\succeq
    \mathbf{C}^{(1)\intercal} (\cL(\Lambda^{(0)}_{1,1})+ \delta \cE)^{\dagger}\mathbf{C}^{(1)} - \mathbf{C}^{(1)\intercal}(\cL(\Lambda^{(0)}_{1,1}))^{\dagger}\bC^{(1)}
\end{align*}
for all $\delta$ small enough.
Indeed, $\mathbf{C}^{(1)}\mb1 = 0$ by the PSD condition in \eqref{eq:convexified_small_gap} so that the RHS is a symmetric matrix of order $\delta$ with range contained in $\mb1^\perp$.

Again by the PSD condition in \eqref{eq:convexified_small_gap}, we have that
\begin{align*}
    \bL^{(2)}\succeq \bC^{(1)\intercal}\cL(\Lambda_{1,1}^{(0)})^{\dagger} \bC^{(1)}.
\end{align*}
Combining the bounds in the previous two displays proves that \eqref{eq:block_matrix} is PSD for all $\delta>0$ small enough.\qedhere

\end{proof}

\subsection{Small-gap optimal algorithms in the Euclidean geometry}

Numerically solving \eqref{eq:convexified_small_gap} exposes the following (numerically) optimal solution (see \nbref{Experiment~3}):
\begin{align}
    \label{eq:numerical_solution}
    \begin{gathered}
    \bH_\lambda^{(1)} = 2\left(\bJ - n \mb1 e_0^\intercal - \frac{1}{n+1}e_n \mb1^\intercal\right),\qquad
    \lambda^{(1)} = 2\left(\mb1 - ne_0 - e_n\right),\qquad
    \alpha^{(1)} = -\frac{2n^2}{n+1},\\
    Y^{(1)} = 2\left(I - \bJ^{-\intercal} - \frac{1}{n+1} e_0(\mb1 - e_0)^\intercal\right),\qquad
    \bL^{(2)} = \frac{4}{(n+1)^2}
\begin{bmatrix}
n & -\mb1^\intercal \\
-\mb1 & (n+1)^2I-(n+2)\mb1\mb1^\intercal
\end{bmatrix}.
\end{gathered}
\end{align}
Here, the block matrix $\bL^{(2)}$ has block coordinates $(0,\set{1,\dots,n})$.

The following theorem applies \cref{thm:convexification} to reconstruct the parameterized algorithmic block $(\bH(\delta),\bG(\delta))$ and \cref{lem:block_composition} to convert the parameterized block to a block algorithm.
\begin{theorem}
\label{thm:block_update}
Fix $n\geq 1$.
There exist $\bar\delta>0$ and a function
$\rho:(0,\bar\delta]\to\R_+$ satisfying
\[
    \rho(\delta)
    =
    \delta-\frac{n^2}{n+1}\delta^2+O(\delta^3)
\]
such that the following holds.
Let $(f,C)$ denote an instance of \eqref{eq:constrained_optimization} with Euclidean curvature $\kappa$ and let
$x_0=y_0\in C$ satisfy
\[
    f(x_0)-f_\star\leq \kappa \delta,
    \qquad 0<\delta\leq\bar\delta.
\]
Then, the algorithm
\begin{align*}
    y_i&=\LMO\left(g_{i-1}-\frac{1}{n+1}g_0\right),\qquad 1\leq i \leq n\\
    x_i&=
    \begin{cases}
    \displaystyle
    \frac{1-2\delta(n-i)}{1-2\delta(n-i-1)}x_{i-1}
    +
    \frac{2\delta}{1-2\delta(n-i-1)}y_i,
    & 1\leq i<n,\\[1.2em]
    \displaystyle
    \frac{1-2\delta n}{n+1}x_0
    +
    \frac{n}{n+1}x_{n-1}
    +
    \frac{2\delta n}{n+1}y_n,
    & i=n,
    \end{cases}
\end{align*}
guarantees $f(x_n)-f_\star\leq\kappa \rho(\delta)$.

In particular, the construction of \cref{lem:block_composition} using this block algorithm and $\rho(\cdot)$ gives a parameter-free horizon-independent algorithm that starting at any feasible initializer returns $z_b$ satisfying
\begin{align*}
    \frac{f(z_b) - f_\star}{\kappa}\leq \frac{(n+1)/n}{N} + o\left(\frac{1}{N}\right),
\end{align*} 
where $b$ is the number of blocks and $N=n_0 + nb$ is the total number of iterations.
\end{theorem}

\begin{proof}
A direct verification shows that \eqref{eq:numerical_solution} is feasible to \eqref{eq:convexified_small_gap} with objective value $-\frac{n^2}{n+1}$.
\cref{prop:small_gap_ADP} supplies a $\bar\delta>0$ so that
\[
    \bH_\lambda(\delta)
    =
    \mb1e_0^\intercal+\delta\bH_\lambda^{(1)},
    \qquad
    \lambda(\delta)=e_0+\delta \lambda^{(1)},
    \qquad
    Y(\delta)=\delta Y^{(1)},
\]
is feasible in \eqref{eq:convexified_algorithm_design}
for all $\delta\in(0,\bar\delta]$ with objective value
\[
    \rho(\delta)
    =
    \delta-\frac{n^2}{n+1}\delta^2+O(\delta^3).
\]

We next apply the ``reverse direction'' construction in the proof of
\cref{thm:convexification} to recover the parameterized algorithm $(\bH(\delta),\bG(\delta))$.
Choose $\Gamma=-2\delta I$. The construction sets
\[
    \bH(\delta)
    =
    \Diag(\bJ \lambda(\delta))^{-1}\bH_\lambda(\delta),
    \qquad
    \bG(\delta)
    =
    \frac{1}{2\delta}Y(\delta)^\intercal,
\]
where the inverse is well defined for all sufficiently small
$\delta>0$. Substituting $Y(\delta)$ shows that $\bG(\delta)$ is a constant matrix:
\[
    \bG
    =
    I-\bJ^{-1}
    -\frac{1}{n+1}(\mb1-e_0)e_0^\intercal.
\]
Since $I-\bJ^{-1}$ has ones on its first subdiagonal and zeros
elsewhere, the LMO directions are
\[
    v_i
    =
    \sum_{j=0}^{i-1}\bG_{i,j}g_j
    =
    g_{i-1}-\frac{1}{n+1}g_0,
    \qquad i=1,\dots,n.
\]

Next, the normalization factors are
\[
    (\bJ \lambda(\delta))_i
    =
    \begin{cases}
        1-2\delta(n-i-1),&0\leq i<n,\\
        1,&i=n.
    \end{cases}
\]
Substituting $\bH_\lambda(\delta)$ into the construction for $\bH(\delta)$ gives
\[
    \bigl(1-2\delta(n-i-1)\bigr)x_i
    =
    \bigl(1-2\delta(n-1)\bigr)x_0
    +2\delta\sum_{j=1}^{i}y_j,
    \qquad 0\leq i<n,
\]
and
\[
    x_n
    =
    (1-2\delta n)x_0
    +\frac{2\delta n}{n+1}\sum_{j=0}^{n}y_j.
\]
Subtracting consecutive identities in the first display yields the expression for $x_i$ in the case $1\leq i < n$. The identity at $i=n-1$ gives
\[
    2\delta\sum_{j=1}^{n-1}y_j
    =
    x_{n-1}-\bigl(1-2\delta(n-1)\bigr)x_0.
\]
Substituting this into the expression for $x_n$ yields the expression for $x_n$ in the theorem statement.
\end{proof}

Finally, the following proposition states that the block update in \cref{thm:block_update} is optimal up to second order.
\begin{proposition}
    \label{prop:block_lower_bound}
Fix $\delta\in(0,1)$ and $n\geq 1$. There exists a $1$-smooth convex function $f$, a closed convex set $C$ with diameter $1$, a tie-breaking rule for its LMO,
and an initializer $y_0\in C$ satisfying $f_0 - f_\star\leq \delta$, so that any $n$-step algorithm of the form \cref{alg:fo-lmo} produces $x_n$ satisfying
\begin{align*}
    f_n - f_\star \geq \delta - \frac{n^2}{n+1}\delta^2 - O(\delta^3).
\end{align*} 
\end{proposition}

The proof of \cref{prop:block_lower_bound} is deferred to \cref{sec:deferred}.

 \section{Auxiliary Points for Intrinsic Geometry \FOO-\LMO{} Algorithms}
\label{sec:intrinsic}

We now turn to the setting where curvature is measured using the intrinsic geometry.
Here, we do not have an exact finite interpolation theorem. Instead, we will work with necessary interpolation conditions and strengthen them using additional proof points.

To see the issue, let $\kappa>0$ and $\delta\in(0,\infty]$. Define
\begin{align*}
    p_\delta^\textup{Int}(\bH,\bG)\coloneqq \sup_{(f,C),y_0}\set{\frac{f_n - f_\star}{\kappa}:\, \begin{array}{l}
    y_0\in C\\
    \frac{f_0 - f_\star}{\kappa}\leq \delta
    \end{array}}.
\end{align*}
This time, the optimization problem is over instances $(f,C)$ with \emph{intrinsic} curvature at most $\kappa$.
Again, by \cref{rem:scaling,lem:curvature_scaling}, we may assume $\kappa = 1$ without loss of generality.
Furthermore, since the intrinsic curvature of an instance cannot increase as the domain $C$ shrinks, we may again assume that $C = \conv\set{y_i}_{i\in\cI_n^\star}$. Thus,
\begin{align*}
    p_\delta^\textup{Int}(\bH,\bG) = \sup_{\substack{\bf,\bg,\bv,\bx,\by\\
    f: \R^d\to\R
    }}\set{f_n - f_\star:\, \begin{array}{l}
    (f, \conv\set{y_i}_{i\in\cI_n^\star})\text{ has unit intrinsic curvature}\\
    f_i = f(x_i),\, g_i = \grad f(x_i)\quad\forall i\in\cI_n^\star\\
    \bx = \tilde \bH \by,\,
    \bv = \tilde\bG \bg\\
    \ip{y_i - y_j, v_i}\leq 0\quad\forall i,j\in\cI_n^\star\\
    f_0 - f_\star \leq \delta
    \end{array}}.
\end{align*}

We can get a valid upper bound on $p_\delta^\textup{Int}(\bH,\bG)$ by replacing the interpolability constraint with any necessary condition on interpolation.
Recall that unit intrinsic curvature for $(f,\conv\set{y_i})$ is the condition that
\begin{align}
    \label{eq:intrinsic_curvature}
    -f(x) + f(x') + \ip{\grad f(x'), x - x'} + \frac{1}{2}\ip{y-y',\grad f(x) - \grad f(x')}^2& \leq 0\quad\forall x,x',y,y' \in \conv\set{y_i}.
\end{align}
Thus, the obvious way to get a necessary condition in terms of only $(\bf,\bg,\bx,\by,\bv)$ is simply to enforce \eqref{eq:intrinsic_curvature} only on $x_i, x_j, y_k, y_l$ with $i,j,k,l\in\cI_n^\star$.
Unfortunately, in our numerical experiments the algorithm design problem using these interpolation inequalities alone was unable to improve upon the standard Frank--Wolfe guarantee (see \cref{subsec:intrinsic_final_algorithms}). On the other hand, the auxiliary point construction below will give strictly stronger guarantees.

\subsection{Auxiliary proof points}

We will strengthen this proof system (i.e., the necessary conditions) by introducing auxiliary proof points.
Let $m\geq n$ and let $\bH^\textup{aux} \in\R^{(m-n)\times \cI_n}$ be an additional row-stochastic matrix.
For $i=1,\dots, m-n$, define
\begin{align*}
    x_{n+i}= \sum_{j\in \cI_n}\bH^\textup{aux}_{i,j} y_j
\end{align*}
so that $x_{n+1},\dots,x_{m}\in\conv(\set{y_i})$.
Our strengthened proof system will be allowed to query the function value and gradient of $f$ at these auxiliary points. We emphasize that this is only for the sake of the analysis and that the algorithm $(\bH, \bG)$ never performs these queries.
Define
$\cI_{m}\coloneqq[0,m]$ and $\cI_{m}^\star\coloneqq \cI_{m}\cup\set{\star}$. Extend $\bf,\bg,\bx$ to have rows indexed by $\cI_{m}^\star$ and redefine
\begin{align*}
    \tilde\bH = \begin{bmatrix}
        \bH & 0\\
    \bH^\textup{aux}& 0\\
    0 & 1
    \end{bmatrix}\in \R^{\cI_m^\star \times \cI_n^\star},\qquad
    \tilde\bG = \begin{bmatrix}
    \bG & 0 & 0\\
    0 & 0 & 1
    \end{bmatrix}\in \R^{\cI_n^\star \times \cI_m^\star}.
\end{align*}
The block partitions above are $\cI_m^\star = (\cI_n, \set{n+1,\dots,m},\star)$ and $\cI_n^\star = (\cI_n, \star)$.
With these definitions, we again have $\bx = \tilde\bH \by$ and $\bv  =\tilde\bG \bg$.
Also extend
\begin{align*}
    \cA_n^m\coloneqq \set{(\bH,\bH^\textup{aux},\bG):\, (\bH,\bG)\in\cA_n,\, \bH^\textup{aux}\in \R^{(m-n)\times \cI_n}\textup{ row-stochastic}}.
\end{align*}

Relaxing \eqref{eq:intrinsic_curvature} to only hold at all $x_i, x_j$ with $i,j\in\cI_m^\star$ and $y_k, y_l$ with $k,l\in \cI_n^\star$ yields the following upper bound on $p_\delta^\textup{Int}(\bH,\bG)$:
\begin{align}
    \label{eq:intr_1}
    \sup_{\substack{
\bf,\bg,\by
}}\set{f_n -f_\star:\, \begin{array}{l}
    f_j - f_i + \ip{\bg\by^\intercal, e_j(e_i - e_j)^\intercal \tilde\bH} + \frac{1}{2}\ip{y_k-y_l, g_i - g_j}^2 \leq 0 \quad\forall i,j\in\cI_{m}^\star,\, k,l\in\cI_n^\star\\
    \ip{\bg\by^\intercal, 
    \tilde\bG^\intercal e_i(e_i - e_j)^\intercal} \leq 0\quad\forall i,j\in\cI_n^\star\\
    f_0 - f_\star \leq \delta
    \end{array}}.
\end{align}
Here, we have substituted out $\bv = \tilde \bG \bg$ and $\bx = \tilde\bH \by$.

There are $\approx n^2m^2$ constraints encoding the curvature condition. This can be reduced to $\approx nm^2$ constraints by introducing additional variables. 
For $i,j\in \cI_m^\star$, introduce a scalar variable $T_{i,j}\geq\max_{k\in\cI_n^\star} \ip{y_k, g_i - g_j}$ and a scalar variable $D_{ij}\geq(T_{ij} + T_{ji})^2$. 
Then,
\begin{align*}
    D_{i,j}\geq (T_{i,j} + T_{j,i})^2 &\geq
    \left(\max_{k\in \cI_n^\star}\ip{y_k, g_i - g_j} - \min_{l\in \cI_n^\star} \ip{y_l, g_i - g_j}\right)^2 
= \max_{k,l\in \cI_n^\star}\ip{y_k - y_l, g_i - g_j}^2,
\end{align*}
so that the smallest admissible value of $D_{i,j}$ is exactly $\max_{k,l\in \cI_n^\star}\ip{y_k - y_l, g_i - g_j}^2$. 
The display below makes this change and relaxes $\bg\by^\intercal$ to an arbitrary matrix $Z\in \R^{\cI_{m}^\star\times \cI_n^\star}$:
\begin{align}
    \label{eq:noneuclidean_worst_case}
    \eqref{eq:intr_1}\leq
    \sup_{\substack{
\bf,Z\\
T,D
}}\set{\ip{e_n - e_\star,\bf}:\, \begin{array}{l}
    \ip{\bf, e_j - e_i} + \ip{Z, e_j(e_i - e_j)^\intercal \tilde\bH} + \frac{1}{2}D_{ij} \leq 0 \quad\forall i,j\in\cI_{m}^\star\\
    D_{i,j}\geq (T_{i,j} + T_{j,i})^2 \quad\forall i,j\in\cI_{m}^\star\\
    \ip{Z, (e_i - e_j)e_k^\intercal}\leq T_{ij}\quad\forall i,j\in\cI_{m}^\star,\, k\in\cI_n^\star\\
    \ip{Z, 
    \tilde\bG^\intercal e_i(e_i - e_j)^\intercal} \leq 0\quad\forall i,j\in\cI_n^\star\\
    \ip{e_0 - e_\star, \bf} \leq \delta\\
    T_{ii}=D_{ii}=0\quad\forall i\in\cI_{m}^\star
    \end{array}}.
\end{align}

The following lemma states the Lagrangian dual of \eqref{eq:noneuclidean_worst_case}.
Its proof is
deferred to \cref{sec:deferred}.
Here and throughout, we adopt the closed-perspective convention that $\frac{c^2}{0}$ is zero if $c=0$ and $+\infty$ if $c\neq 0$.
\begin{lemma}
    \label{lem:intrinsic_dual}
Fix $\delta\in(0,\infty]$. Let $(\bH,\bH^\textup{aux},\bG)\in\cA_n^m$. Then, $p_\delta^\textup{Int}(\bH,\bG) \leq \bar p_{\delta}^\textup{Int}(\bH,\bH^\textup{aux},\bG)$ where
\begin{align*}
    \bar p_\delta^\textup{Int}(\bH,\bH^\textup{aux},\bG)\coloneqq 
    \min_{(\alpha, \Lambda, \Psi, (\Theta_k))\in \cC_\delta^\textup{Int}}\set{\frac{1}{2}\sum_{i<j}\frac{\left(\sum_k \Theta_k\right)_{ij}^2}{\Lambda_{ij}+\Lambda_{ji}} + \alpha\delta:\, 
        \Lambda^\intercal\tilde\bH-\sum_k \Theta_k^\intercal\mb1 e_k^\intercal -\tilde\bG^\intercal\Psi=0}
\end{align*}
and
\begin{align*}
    \cC_{\delta}^\textup{Int}\coloneqq \set{(\alpha,\Lambda,\Psi, (\Theta_k)):\, \begin{array}{l}
    \alpha\geq 0\\
    \Lambda,\, \Theta_k \in\R^{\cI_{m}^\star \times\cI_{m}^\star} \text{ has nonnegative off-diagonal entries}\\
    \Psi\in\R^{\cI_{n}^\star\times\cI_{n}^\star} \text{ has nonnegative off-diagonal entries}\\
    \Lambda^\intercal\mb1 = 0\\
    \Psi\mb1 =0 \\
    \Theta_k\mb1 =0 \quad\forall k\in \cI_n^\star\\
    \sum_k \Theta_k \text{ is symmetric}\\
    e_n - e_\star = -\Lambda\mb1 +\alpha (e_0 -e_\star)
    \end{array}}.
\end{align*}
Here, $(\Theta_k)$ is shorthand for $(\Theta_k)_{k\in\cI_n^\star}$.
\end{lemma}

\subsection{The Intrinsic Geometry ADP}

Inspired by the convexification of the algorithm design problem in the Euclidean curvature setting, we will also define a restricted certificate set $\bar \cC_\delta^\textup{Int}$ enforcing that $\Psi$ is upper triangular:
\begin{align*}
    \bar \cC_\delta^\textup{Int} \coloneqq \set{(\alpha,\Lambda,\Psi, (\Theta_k))\in \cC_\delta^\textup{Int}:\, \Psi\textup{ upper triangular}}.
\end{align*}
This will allow us to convexify at least part of the \emph{restricted algorithm design problem}:
\begin{align}
    \label{eq:non_euclidean_algorithm_design}
    &\inf_{\substack{
        (\bH,\bH^\textup{aux},\bG)\in\cA_n^m\\
        (\alpha,\Lambda,\Psi,(\Theta_k))\in
        \bar\cC_{\delta}^\textup{Int}
    }}\set{\frac{1}{2}\sum_{i<j}\frac{\left(\sum_k \Theta_k\right)_{ij}^2}{\Lambda_{ij}+\Lambda_{ji}} + \alpha\delta:\, 
        \Lambda^\intercal\tilde\bH-\sum_k \Theta_k^\intercal\mb1 e_k^\intercal -\tilde\bG^\intercal\Psi=0}.
\end{align}

\begin{lemma}
    \label{lem:partial_convex}
Fix $1\leq n\leq m$ and $\delta\in (0,\infty]$.
Consider the problem
\begin{align}
    \label{eq:partial_convex}
    \inf_{\substack{
    \alpha,\,
    \bH,\,
    \bH^\textup{aux}\\
    \Lambda,\,
   (\Theta_k),\,   Y 
    }}\set{ \frac{1}{2}\sum_{i<j}\frac{\left(\sum_k \Theta_k\right)_{ij}^2}{\Lambda_{ij}+\Lambda_{ji}} + \alpha\delta:\, \begin{array}{l}
    \bH\in \R^{\cI_n\times \cI_n}\textup{ lower triangular row-stochastic}\\
    \bH^\textup{aux}\in \R^{(m-n)\times \cI_n}\textup{ row-stochastic}\\
    \alpha \geq 0\\
    \Lambda\in \R^{\cI_m^\star \times \cI_m^\star}\textup{ nonnegative off-diagonal entries}\\
    \Lambda^\intercal\mb1 = 0\\
    e_n - e_\star = -\Lambda\mb1 + \alpha (e_0 - e_\star)\\
    \Theta_k\in \R^{\cI_m^\star \times \cI_m^\star}\textup{ nonnegative off-diagonal entries}\\
    Y \in \R^{\cI_n \times \cI_n}\textup{ strictly upper triangular}\\
    \Theta_k\mb1 = 0\qquad\forall k\in \cI_n^\star\\
    \sum_k \Theta_k \textup{ is symmetric}\\
    \Lambda^\intercal \tilde\bH - \sum_k \Theta_k^\intercal\mb1 e_k^\intercal = \begin{bmatrix}
    Y & -Y\mb1 \\
    0 & 0
    \end{bmatrix}
    \end{array}}.
\end{align}
Here, the block matrix on the final line has rows indexed by $(\cI_n, \set{n+1,\dots,m,\star})$ and columns indexed by $(\cI_n,\star)$.
Given any feasible solution of \eqref{eq:non_euclidean_algorithm_design} or \eqref{eq:partial_convex}, there exists a feasible solution for the other problem with the same objective value.
\end{lemma}
\begin{proof}
Fix a solution to \eqref{eq:non_euclidean_algorithm_design}. Since $\bG$ is strictly lower triangular and $\Psi$ is upper triangular with zero row sums, we can write
\begin{align*}
    \tilde\bG^\intercal\Psi = \begin{bmatrix}
    \bG^\intercal & 0\\
    0 & 0\\
    0& 1
    \end{bmatrix}\begin{bmatrix}
    \Psi_{1,1} & -\Psi_{1,1}\mb1 \\
    0 & 0
    \end{bmatrix} = \begin{bmatrix}
    \bG^\intercal \Psi_{1,1} & -( \bG^\intercal \Psi_{1,1})\mb1\\
    0 & 0\\
    0 & 0
    \end{bmatrix} = \begin{bmatrix}
    Y & -Y\mb1\\
    0 & 0\\
    0 & 0
    \end{bmatrix}
\end{align*}
for some 
upper triangular $\Psi_{1,1}$ and strictly upper triangular $Y$. 
This proves the forward direction.

In the reverse direction, fix a solution to \eqref{eq:partial_convex} so that $Y$ is strictly upper triangular.
Set $\bG = -Y^\intercal$ and
\begin{align*}
    \Psi = \begin{bmatrix}
    -I & \mb1\\
    0 & 0
    \end{bmatrix}\qquad \text{so that}\qquad 
    \tilde\bG^\intercal\Psi &= \begin{bmatrix}
    Y & -Y\mb1\\
    0 & 0
    \end{bmatrix}.
\end{align*}
Then, $\bG$ is strictly lower triangular, $\Psi\mb1 = 0$ and $\Psi$
is upper triangular with nonnegative off-diagonal entries.
\end{proof}

\subsection{Small-gap algorithm design problem}

We will search numerically for a small-gap algorithm. We will adopt the following parameterization:
\begin{align}
    \label{eq:parameterized_ansatz_intrinsic}
\begin{gathered}
    \bH(\delta) = \mb1 e_0^\intercal  + \delta\bH^{(1)},\qquad
    \bH^\textup{aux}(\delta) = \mb1 e_0^\intercal  + \delta\bH^{\textup{aux},(1)}\\
    \Lambda(\delta) = \Lambda^{(0)} + \delta\Lambda^{(1)},\qquad
    \Theta_k(\delta) = \delta \Theta_k^{(1)} + \delta^2 \Theta_k^{(2)},\qquad
    \alpha(\delta) = 1 + \delta\alpha^{(1)},\qquad
    Y(\delta) = \delta Y^{(1)} + \delta^2 Y^{(2)}
\end{gathered}
\end{align}
and optimize over the coefficient matrices and scalar.

We will also attempt to control the necessary burn-in iterations (controlled by $\bar\delta$) explicitly.
Thus, we want coefficient matrices and scalar so that \eqref{eq:parameterized_ansatz_intrinsic} is feasible in \eqref{eq:partial_convex} for all $\delta \in (0,\bar\delta]$. Furthermore, we want $\lim_{B\to\infty}\rho^B(\delta) = 0$ for all $\delta\in (0, \bar \delta]$.

\begin{lemma}
    \label{lem:intrinsic_adp_constraints}
The parameterized solution \eqref{eq:parameterized_ansatz_intrinsic} is feasible in \eqref{eq:partial_convex} for all $\delta \in (0,\bar\delta]$ if and only if:
\begin{align*}
    &\begin{cases}
    \bH(\bar\delta)\in \R^{\cI_n\times \cI_n}\textup{ lower triangular row-stochastic}\\
    \bH^\textup{aux}(\bar\delta) \in \R^{(m-n)\times \cI_n}\textup{ row-stochastic}\\
    \alpha(\bar\delta) \geq 0\\
    \Lambda(0),\,\Lambda(\bar\delta)\in \R^{\cI_m^\star \times \cI_m^\star}\textup{ nonnegative off-diagonal entries}\\
    \Lambda(0)^\intercal\mb1 = \Lambda(\bar\delta)^\intercal\mb1 = 0\\
    e_n - e_\star = -\Lambda(0)\mb1 + (e_0 - e_\star) = -\Lambda(\bar\delta)\mb1 + \alpha(\bar\delta) (e_0 - e_\star)
    \end{cases}\\
    &\begin{cases}
    \Theta_k^{(1)},\, \Theta_k^{(1)} + \bar \delta \Theta_k^{(2)}\in \R^{\cI_m^\star \times \cI_m^\star}\textup{ nonnegative off-diagonal entries}\\
    Y^{(1)},\, Y^{(2)} \in \R^{\cI_n \times \cI_n}\textup{ strictly upper triangular}\\
    \Theta_k^{(1)}\mb1 =\Theta_k^{(2)}\mb1= 0\qquad\forall k\in \cI_n^\star\\
    \sum_k \Theta_k^{(1)},\, \sum_k \Theta_k^{(2)}\textup{ symmetric}
    \end{cases}\\
      &  \begin{cases}
    \Lambda^{(0)\intercal} \tilde\bH^{(0)} = 0\\
    \Lambda^{(0)\intercal} \tilde\bH^{(1)}
    +\Lambda^{(1)\intercal} \tilde\bH^{(0)}
    - \sum_k \Theta_k^{(1)\intercal}\mb1 e_k^\intercal = \begin{bmatrix}
    Y^{(1)} & -Y^{(1)}\mb1 \\
    0 & 0
    \end{bmatrix}\\
    \Lambda^{(1)\intercal} \tilde\bH^{(1)} - \sum_k \Theta_k^{(2)\intercal}\mb1 e_k^\intercal = \begin{bmatrix}
    Y^{(2)} & -Y^{(2)}\mb1 \\
    0 & 0
    \end{bmatrix}
    \end{cases}
\end{align*}
\end{lemma}
\begin{proof}
The first six constraints in \eqref{eq:partial_convex} are convex constraints in $\bH(\delta), \bH^\textup{aux}(\delta), \alpha(\delta), \Lambda(\delta)$. Since the parameterization \eqref{eq:parameterized_ansatz_intrinsic} sets these variables to be affine in $\delta$,
we deduce that
the first six constraints in \eqref{eq:partial_convex} are satisfied by \eqref{eq:parameterized_ansatz_intrinsic} for all $\delta\in[0,\bar\delta]$ if and only if they are satisfied at the endpoints $0$ and $\bar\delta$. This gives the first batch of constraints in the lemma statement.

The next four constraints in \eqref{eq:partial_convex} are conic constraints in $\Theta_k(\delta), Y(\delta)$. Note that both $\Theta_k(\delta)$ and $Y(\delta)$ can be written as $\delta \times(\text{affine in $\delta$})$. We deduce that the next four constraints in \eqref{eq:partial_convex} are satisfied by \eqref{eq:parameterized_ansatz_intrinsic} for all $\delta\in[0,\bar\delta]$ if and only if they are satisfied at the choices
\begin{align*}
    (\Theta^{(1)}, Y^{(1)}),\qquad\text{and}\qquad
    (\Theta^{(1)} + \bar\delta \Theta^{(2)}, Y^{(1)} + \bar\delta Y^{(2)}).
\end{align*}
This gives the second batch of constraints in the lemma statement.

Finally, the last constraint of \eqref{eq:partial_convex} is the identity:
\begin{align*}
     \Lambda(\delta)^\intercal \tilde\bH(\delta) - \sum_k \Theta_k(\delta)^\intercal\mb1 e_k^\intercal = \begin{bmatrix}
    Y(\delta) & -Y(\delta)\mb1 \\
    0 & 0
    \end{bmatrix}.
\end{align*}
Our solution \eqref{eq:parameterized_ansatz_intrinsic} 
is polynomial in $\delta$. Thus, this constraint holds for all $\delta\in[0,\bar\delta]$ if and only if it holds as a polynomial identity (in $\delta$). Equating the constant, linear, and quadratic coefficients in $\delta$ gives the final three constraints in the lemma statement.
\end{proof}

The following lemma explicitly computes the objective value $\rho(\delta)$ of the parameterized solution \eqref{eq:parameterized_ansatz_intrinsic}.

\begin{lemma}
\label{lem:intrinsic_adp_objective}
Suppose \eqref{eq:parameterized_ansatz_intrinsic} satisfies the conditions of \cref{lem:intrinsic_adp_constraints}. 
Define
\begin{align*}
    -c \coloneqq
    \alpha^{(1)} + \frac{1}{2}\sum_{i<j}\frac{ (\sum_k \Theta_k^{(1)})_{i,j}^2}{\Lambda(0)_{i,j}+\Lambda(0)_{j,i}},\qquad
    -c_\textup{end} \coloneqq
    \alpha^{(1)} + \frac{1}{2}\sum_{i<j}\frac{ (\sum_k \Theta_k^{(1)}+\bar\delta\Theta_k^{(2)})_{i,j}^2}{\Lambda(\bar\delta)_{i,j}+\Lambda(\bar\delta)_{j,i}}.
\end{align*}
Suppose $c,c_\textup{end}$ are both positive. Then, the objective value of \eqref{eq:parameterized_ansatz_intrinsic} in \eqref{eq:partial_convex} is bounded above by
\begin{align*}
    \rho(\delta) \coloneqq \delta - c\delta^2 + \delta^3\frac{c- c_\textup{end}}{\bar\delta}.
\end{align*}
Furthermore, for any $\delta_0 \in(0,\bar\delta]$, iterated application $\delta_{b+1} = \rho(\delta_b)$ produces a sequence converging to zero.
\end{lemma}
\begin{proof}
For all $\delta\in(0,\bar\delta]$, the objective function in \eqref{eq:partial_convex} is
\begin{align*}
    \frac{1}{2}\sum_{i<j}\frac{\left(\sum_k \Theta_k(\delta)\right)_{i,j}^2}{\Lambda(\delta)_{i,j} +\Lambda(\delta)_{j,i}} + \alpha(\delta)\delta
    = \delta + \delta^2\left[\alpha^{(1)} + \frac{1}{2}\sum_{i<j}\frac{\left(\sum_k \Theta_k^{(1)} + \delta
    \Theta_k^{(2)}\right)_{i,j}^2}{\Lambda(\delta)_{i,j} +\Lambda(\delta)_{j,i}}\right].
\end{align*}
By \cref{lem:intrinsic_adp_constraints}, we have that $\Lambda(\delta)_{i,j} +\Lambda(\delta)_{j,i}$ is nonnegative for all $\delta\in[0,\bar\delta]$. Thus, the square bracketed-term is a convex function of $\delta\in[0,\bar\delta]$ and we can bound it above by the line connecting its two endpoints $-c$ and $-c_\textup{end}$.
\begin{gather*}
    \dots \leq \delta + \delta^2\left[-c + \delta\left(-c_\textup{end} +c\right)/\bar\delta\right]
    = \delta -c \delta^2 + \delta^3\left(c - c_\textup{end}\right)/\bar\delta = \rho(\delta).
\end{gather*}

Now, suppose $\delta_0 \in(0,\bar\delta]$ and set $\delta_{b+1} = \rho(\delta_b)$. We have the uniform bound
\begin{align*}
    \delta_{b+1} = \rho(\delta_b) \leq \delta_b - \min(c,c_\textup{end})\delta_b^2.
\end{align*}
Thus, $\delta_{b}$ is a decreasing nonnegative sequence and has a limit $\delta_{\infty}$. Taking the limit in both sides shows this limit is zero.
\end{proof}

The following proposition puts the pieces together and derives the small-gap intrinsic geometry ADP. We specify a burn-in period via $\bar\delta$ and a bound on the convergence rate near $\bar\delta$ via $c_\textup{end}$ then optimize the asymptotic constant.

\begin{proposition}
\label{prop:small_gap_adp_intrinsic}
Let $1\leq n\leq m$ and $\bar\delta, c_\textup{end}>0$. Consider the optimization problem 
    \begin{align}
            \label{eq:small_gap_adp_intrinsic}
    \inf_{\substack{
    \alpha^{(1)},
    \bH^{(1)},\bH^{\textup{aux},(1)},
    \Lambda^{(0)},\Lambda^{(1)},\\
    (\Theta_k^{(1)}), (\Theta_k^{(2)}),
   Y^{(1)}, Y^{(2)}
    }}\set{\alpha^{(1)} + \sum_{i<j}\frac{\left(\sum_k \Theta_k^{(1)}\right)_{i,j}^2}{2(\Lambda^{(0)}_{i,j}+\Lambda^{(0)}_{j,i})} :\, \begin{array}{l}
    \text{conditions in \cref{lem:intrinsic_adp_constraints}}\\
    \alpha^{(1)} + \sum_{i<j}\frac{\left(\sum_k \Theta_k^{(1)} + \bar\delta\Theta_k^{(2)}\right)_{i,j}^2}{2(\Lambda(\bar\delta)_{i,j}+\Lambda(\bar\delta)_{j,i})} \leq -c_\textup{end}
    \end{array}}.
\end{align}
Fix any feasible solution to this problem with finite objective value $-c$ and define the parametric solution \eqref{eq:parameterized_ansatz_intrinsic}. Then for all $\delta\in (0,\bar\delta]$, this parameterized solution is feasible in \eqref{eq:partial_convex} with objective value bounded by
\begin{align*}
    \rho(\delta)\coloneqq \delta - c\delta^2 + \delta^3\left(\frac{c - c_\textup{end}}{\bar\delta}\right).
\end{align*}
\end{proposition}

\subsection{Improved small-gap algorithms in the intrinsic geometry}
\label{subsec:intrinsic_final_algorithms}

The small-gap algorithm design problem \eqref{eq:small_gap_adp_intrinsic} is a nonconvex ``bilinear SOCP''. That is, the objective function and most constraints are second-order cone representable. The only exceptions are the final two constraints in \cref{lem:intrinsic_adp_constraints} which include the bilinear terms $\Lambda^{(0)\intercal}\tilde\bH^{(1)}$ and $\Lambda^{(1)\intercal}\tilde\bH^{(1)}$.

To solve \eqref{eq:small_gap_adp_intrinsic}, we 
fix $n$ and an initial $m$, 
randomly initialize and then perform a local search by repeatedly linearizing these two bilinear terms. 
In our implementation, we additionally prune away an auxiliary point if it converges towards another auxiliary point or one of the iterates. 
See \nbref{Experiment~4} for implementation details.

\cref{fig:intrinsic_2} below shows experiments for
$n=2$ and initial $m = 2,3,\dots,20$.
We set $\bar \delta = \frac{1}{11}$ and $c_\textup{end} =  \frac{11}{12}$ in these experiments. These choices correspond to requiring the algorithmic block to be available after a burn-in of $20$ standard Frank--Wolfe iterations and that the improvement at $\bar\delta$ is no worse than the standard Frank--Wolfe update.
For each $n$ and initial $m$, we run our local search procedure from 20 random starts to find block algorithms with the prescribed $n$ and some output $m$ that may be strictly less than the original input $m$.
\cref{fig:intrinsic_2} plots the resulting coefficient achieved best block algorithm found in this way (compare to the Frank--Wolfe reference value of $2$) for a given output value of $m$.
\cref{fig:intrinsic_3} shows the analogous plot for $n=3$ and initial $m = 3,4,\dots,20$, $\bar\delta = \frac{1}{11}$ and $c_\textup{end} = \frac{33}{25}$.

\cref{fig:intrinsic_numerics} shows that when one sets $m=n$ (i.e., with no auxiliary proof points), that this procedure is unable to identify algorithms improving upon the asymptotic $2/n$ convergence guarantee of the standard Frank--Wolfe algorithm. On the other hand, including just one auxiliary proof point improves this constant. Furthermore, in both plots, we see diminishing returns as $m$ gets larger and the curve flattens.

\begin{figure}[htbp]
\centering
\subfloat[\centering $n=2$\label{fig:intrinsic_2}]{{\includegraphics[width=7cm]{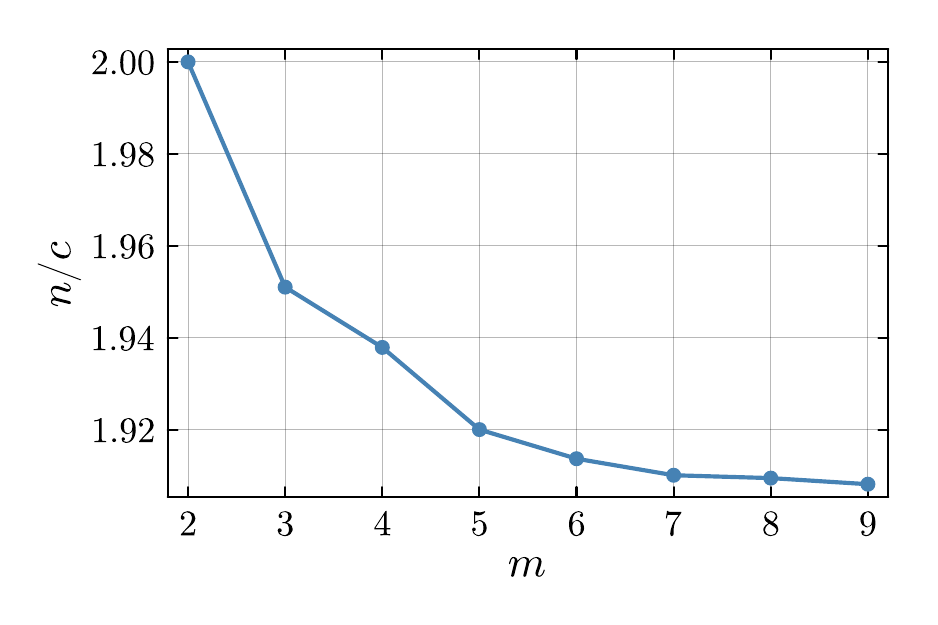}}}\qquad
\subfloat[\centering $n=3$\label{fig:intrinsic_3}]{{\includegraphics[width=7cm]
{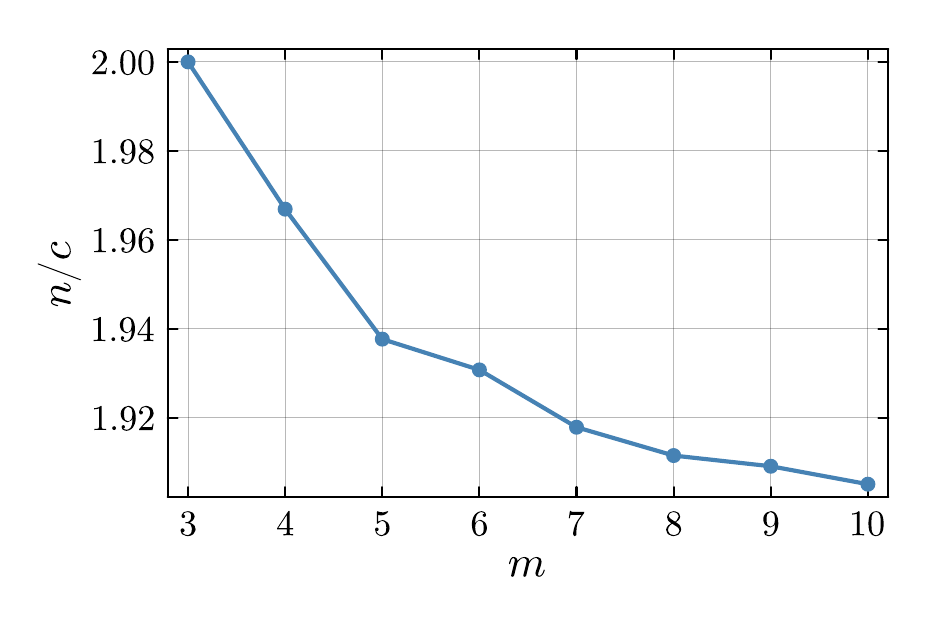}}}\caption{The figures above plot the asymptotic constant of the best algorithm found using the small-gap ADP methodology in the intrinsic curvature setting. We set the burn-in $\bar \delta = \frac{1}{11}$ corresponding to 20 iterations of the standard Frank--Wolfe method.
The two panels are reproduced in \nbref{Experiment~4.1} and \nbref{Experiment~4.2}, respectively.
}
\label{fig:intrinsic_numerics}
\end{figure}

The following theorem takes a numerical solution for $(n,m)=(2,8)$, approximates it by rational data, verifies that all constraints are satisfied in exact rational arithmetic, and presents the resulting algorithm.

\begin{theorem}
\label{thm:intrinsic_rational_block}
Set
\[
    \rho(\delta)=\delta-c\delta^2+
  11(c-c_\textup{end})\,\delta^3,
    \qquad c=\frac{200}{191},\qquad c_\textup{end}=\frac{11}{12}.
\]
Let $(f,C)$ be an instance of \eqref{eq:constrained_optimization} with intrinsic curvature $\kappa$.
Starting from any point in $C$, run $20$ iterations of standard Frank--Wolfe, let $z_0$ denote its output and
set $\delta_0 = \frac{1}{11}$.
Then, repeatedly for $b= 0,1,\dots$, set
$x_0 = y_0 = z_b$, 
\begin{align*}
    y_1&=\LMO(g_0),\\
    x_1&=\left(1-\frac{23}{18}\delta_b\right)x_0
        +\frac{23}{18}\delta_b\,y_1,\\
    y_2&=\LMO\!\left(g_1-\frac{40+12\delta_b}{229+12\delta_b}g_0\right),\\
    x_2&=\left(1-\frac{21}{10}\delta_b\right)x_0
        +\frac{21}{20}\delta_b\,(y_1+y_2),
\end{align*}
where $g_i = \grad f(x_i)$, and then define $\delta_{b+1} = \rho(\delta_b)$ and $z_{b+1} = x_2$.
At the end of block $b$, the output $z_{b+1}$ satisfies
\[
    \frac{f(z_{b+1})-f_\star}{\kappa}
    \leq \frac{1.91}{N}+o\!\left(\frac{1}{N}\right),
    \qquad N=20+2(b+1),
\]
as $b\to\infty$.
\end{theorem}
\begin{proof}
The coefficient matrices for the two-step block are
\begin{align*}
    \bH^{(1)} &=
    \begin{bmatrix}
        0 & 0 & 0\\
        -23/18 & 23/18 & 0\\
        -21/10 & 21/20 & 21/20
    \end{bmatrix},\qquad
    Y^{(1)} =
    \begin{bmatrix}
        0 & -21/20 & 2/9\\
        0 & 0 & -229/180\\
        0 & 0 & 0
    \end{bmatrix},
    \qquad Y^{(2)} =
    \begin{bmatrix}
        0 & 0 & 1/15\\
        0 & 0 & -1/15\\
        0 & 0 & 0
    \end{bmatrix}.
\end{align*}
\nbref{Experiment~5}
presents the full rational certificate and verifies the conditions in \cref{prop:small_gap_adp_intrinsic} in exact rational arithmetic with $\bar \delta = \frac{1}{11}$ and objective value $\leq -\frac{200}{191}$.
The convergence guarantee then follows from \cref{prop:small_gap_adp_intrinsic} and the fact that 20 iterations of standard Frank--Wolfe ensure $\frac{f(z_0) - f_\star}{\kappa} \leq \frac{1}{11}=\bar\delta$.

We next use \cref{lem:partial_convex} to recover the two-step algorithm. The iterate weights are given by
\[
    \bH(\delta)=\mb1 e_0^\intercal+\delta\bH^{(1)}.
\]
The \LMO{} directions are given by the rows of $-Y(\delta)^\intercal$. Dividing this matrix by $\delta>0$ preserves the \LMO{} minimizers and gives
\[
    \bG(\delta)=-\bigl(Y^{(1)}+\delta Y^{(2)}\bigr)^\intercal.
\]
The two directions are therefore
\[
    v_1=\frac{21}{20}g_0,
    \qquad
    v_2=\frac{229+12\delta}{180}
    \left(g_1-\frac{40+12\delta}{229+12\delta}g_0\right).
\]
Removing the positive factors gives the \LMO{} queries in the theorem. 
The updates for $x_1,\,x_2$ can be read directly from $\bH^{(0)}, \bH^{(1)}$.
\end{proof}

\section*{AI Disclosure Statement}
The authors used generative AI (including ChatGPT) during the preparation of this paper.
These tools assisted in writing Julia code for the numerical experiments. The code that appears in the
\href{\notebookurl}{\texttt{Julia Notebook}}
has been thoroughly audited by the authors.
An initial proof of \cref{prop:block_lower_bound} was first discovered by ChatGPT. The proof that appears in \cref{sec:deferred} was re-derived and written entirely by the authors. The authors take full responsibility for all content.

\section*{Acknowledgments}
This work was supported in part by a grant of access to OpenAI models through the ChatGPT for Academic Researchers program.

\bibliographystyle{plainnat}

\appendix
\crefalias{section}{appendix}
\section{Deferred proofs}
\label{sec:deferred}

\begin{proof}[Proof of \cref{lem:dual_sdp}]
The first set of inequalities in \eqref{eq:primal_fixed_H_G} holds at equality whenever $i=j$. Thus we may aggregate the first set of inequalities with dual weights $\Lambda \in\R^{\cI_\star^2}$
where $\Lambda$ has nonnegative off-diagonal entries. By changing the diagonal entries, we may without loss of generality assume $\Lambda^\intercal\mb1 = 0$.
This aggregation gives
\begin{align*}
    -\ip{\bf,\Lambda\mb1} + \ip{Z_{1,2},\Lambda^\intercal \tilde\bH} + \frac{1}{2}\ip{Z_{1,1},\cL(\Lambda)}\leq 0.
\end{align*}

The second set of constraints is symmetric (the constraints for $i,j$ and $j,i$ are equivalent). We aggregate the second set of inequalities with dual weights $\Phi \in\R^{\cI_\star^2}$
where $\Phi$ is nonnegative and symmetric.
This gives
\begin{align*}
    \frac{1}{2}\ip{Z_{2,2},\cL(\Phi)} \leq \frac{1}{2} \mb1^\intercal\Phi\mb 1.
\end{align*}

The third set of constraints holds at equality whenever $i=j$, thus we may aggregate it with dual weights $\Psi \in\R^{\cI_\star\times\cI_\star}$ where $\Psi$ has nonnegative off-diagonal entries. By changing the diagonal entries, we may without loss of generality assume $\Psi\mb 1 = 0$.
This aggregation gives
\begin{align*}
    -\ip{Z_{1,2}, \tilde\bG^\intercal\Psi} \leq 0
\end{align*}

Finally, if $\alpha\geq 0$, the last constraint implies
$\ip{\bf, \alpha (e_0-e_\star)} \leq \alpha \delta$.

Summing up these inequalities gives
\begin{align*}
    \ip{\bf, \alpha (e_0-e_\star) - \Lambda \mb 1} + \frac{1}{2}\ip{Z,
    \begin{bmatrix}
    \cL(\Lambda) & \Lambda^\intercal\tilde\bH - \tilde\bG^\intercal\Psi\\
    (\Lambda^\intercal\tilde\bH - \tilde\bG^\intercal\Psi)^\intercal & \cL(\Phi)
    \end{bmatrix}} &\leq \left(\frac{\mb1^\intercal\Phi\mb 1}{2} + \alpha \delta\right).\qedhere
\end{align*}
\end{proof}

\begin{proof}[Proof of \cref{lem:Lambda_parameterization}]
The reverse direction is a direct calculation. 
We prove the forward direction.

Note that $-\bJ^{-\intercal}$ has $1$s on the first superdiagonal, $-1$s on the diagonal, and $0$s everywhere else. Thus, we can parameterize
\begin{align*}
    \Lambda = \begin{bmatrix}
    \Diag(a) - \Diag(b)\bJ^{-\intercal} &\\
    c^\intercal & 0
    \end{bmatrix}
\end{align*}
for some $a,b,c\in\R^{\cI_N}$ where $b_N = 0$ and $b,c \geq0$.

Set $\lambda = c +\alpha e_0$. As $c\geq 0$, we have $\lambda\geq\alpha e_0$.
Next, 
write condition that $\alpha(e_0-e_\star)- \Lambda\mb1 = e_N - e_\star$ on the two blocks $\cI_\star = \cI_N \cup\set{\star}$:
\begin{align*}
    \alpha e_0 - a = e_N\qquad\text{and}\qquad
    -\alpha - c^\intercal\mb1 = -1.
\end{align*}
This gives $\mb1^\intercal \lambda = 1$ and
    $a = \alpha e_0 - e_N$.

Next, the condition that $\Lambda^\intercal\mb1 = 0$ implies that
\begin{align*}
    0 &= a - \bJ^{-1}b + c
    =(\alpha e_0 -e_N) - \bJ^{-1}b + (\lambda - \alpha e_0)
    = -\bJ^{-1}b + (\lambda - e_N).
\end{align*}
Solving for $b$ gives $b = \bJ (\lambda-e_N)$.

It remains to rewrite
\begin{align*}
    \Diag(a) - \Diag(b)\bJ^{-\intercal} &= \Diag(\alpha e_0 - e_N) - \Diag(\bJ (\lambda - e_N))\bJ^{-\intercal} = \alpha e_0e_0^\intercal - \Diag(\bJ \lambda)\bJ^{-\intercal},
\end{align*}
where the second equality notes that $\Diag(\bJ e_N)\bJ^{-\intercal} = e_Ne_N^\intercal$.
\end{proof}

\begin{proof}[Proof of \cref{lem:intrinsic_dual}]
We derive the Lagrangian dual of the primal problem~\eqref{eq:noneuclidean_worst_case}.

In \eqref{eq:noneuclidean_worst_case}, we will treat the diagonal entries $D_{i,i}= T_{i,i}=0$ as constants and not as variables so that \eqref{eq:noneuclidean_worst_case} has five sets of constraints.
We define Lagrange multipliers $\Lambda_{ij}$, $\eta_{ij}$, $(\Theta_k)_{ij}$, $\Psi_{ij}$, $\alpha$ for those constraints.
We will require $\alpha\geq 0$.
On the other hand, since the first four sets of constraints are identically zero when $i= j$, we only need that
$\Lambda_{ij}$, $\eta_{ij}$, $(\Theta_k)_{ij}$, $\Psi_{ij}$ are nonnegative for $i\neq j$ and can be arbitrary for $i= j$. 
The following choices will help us simplify the Lagrangian:
\begin{gather*}
\Lambda^\intercal\mb1 = 0,\qquad \Theta_k\mb1 = 0,\,\forall k,\qquad
\Psi\mb1 = 0,\qquad
\eta_{i,i} = \frac{1}{2}\Lambda_{i,i},\,\forall i.
\end{gather*}

The Lagrangian is given by
\begin{align*}
&\cL(\bf, Z, T, D, \Lambda, \eta, (\Theta_k), \Psi,\alpha) \\
&\qquad= \ip{ \bf, e_n-e_{\star} } 
- \sum_{i,j}\Lambda_{i,j}\left(\ip{ \bf, e_j-e_i} + \ip{ 
 Z, e_j(e_i-e_j)^\intercal\tilde{\bH} } + \frac12 D_{ij}\right)
  -\sum_{i,j} \eta_{ij} ((T_{ij} + T_{ji})^2 - D_{ij})\\
  &\qquad\qquad - \sum_{k}\sum_{i, j}(\Theta_k)_{ij}(\ip{ Z, (e_i-e_j)e_k^\intercal} -T_{ij} )
  -\sum_{i , j} \Psi_{ij}(Z, \tilde{\bG}^\intercal e_i(e_i-e_j)^\intercal) -\alpha(\ip{ \bf, e_0 - e_\star } - \delta)\\
  &\qquad= \ip{ \bf, e_n-e_{\star} - (\Lambda^\intercal\mb1 - \Lambda\mb1) - \alpha(e_0-e_\star)} 
- \ip{ 
 Z, 
 (\Lambda^\intercal - \Diag(\Lambda^\intercal\mb1))
 \tilde{\bH} + \tilde{\bG}^\intercal (
  \Diag(\Psi\mb1) - \Psi)
  + \sum_{k}(\Theta_k\mb1 e_k^\intercal - \Theta_k^\intercal\mb1 e_k^\intercal)
  }\\
  &\qquad\qquad
 +\ip{\eta - \frac{1}{2}\Lambda,D}
  +\sum_{i,j} \left(\left(\sum_{k}\Theta_k\right)_{ij}T_{ij} - \eta_{ij} ((T_{ij} + T_{ji})^2)\right)
 +\alpha\delta\\
  &\qquad= \ip{ \bf, e_n-e_{\star} + \Lambda\mb1 - \alpha(e_0-e_\star)} 
- \ip{ 
 Z, 
 \Lambda^\intercal
 \tilde{\bH} - \tilde{\bG}^\intercal\Psi
  - \sum_{k}\Theta_k^\intercal\mb1 e_k^\intercal
  }\\
  &\qquad\qquad
 +\ip{\eta - \frac{1}{2}\Lambda,D}
  +\sum_{i,j} \left(\left(\sum_{k}\Theta_k\right)_{ij}T_{ij} - \eta_{ij} ((T_{ij} + T_{ji})^2)\right)
 +\alpha\delta.
\end{align*} 

Now consider the Lagrangian dual
\begin{align*}
    \inf_{\Lambda,\eta,(\Theta_k), \Psi,\alpha}\sup_{\bf,Z,T,D}\cL(\bf, Z, T, D, \Lambda, \eta, (\Theta_k), \Psi,\alpha).
\end{align*}

Note that $\bf,Z,D$ are free variables. Thus, the supremum over these variables is finite if and only if
\begin{align*}
    e_n-e_{\star} + \Lambda\mb1 - \alpha(e_0-e_\star) = 0,\qquad
    \Lambda^\intercal\tilde\bH - \tilde\bG^\intercal\Psi - \sum_k \Theta_k^\intercal\mb1 e_k^\intercal=0,\qquad
    \eta - \frac{1}{2}\Lambda = 0.
\end{align*}
We will rewrite the supremum in the term involving $T$ as
\begin{align*}
    \sum_{i<j}\sup_{T_{ij},T_{ji}}\left(\left(\sum_{k}\Theta_k\right)_{ij}T_{ij}
    +\left(\sum_{k}\Theta_k\right)_{ji}T_{ji}
    - (\eta_{ij}+\eta_{ji}) ((T_{ij} + T_{ji})^2)\right).
\end{align*}
A necessary condition for this supremum to be finite is that $\sum_k \Theta_k$ is symmetric as otherwise, one could set $T_{ij} = - T_{ji}$ to either $\pm\infty$.
Now, assuming that $\sum_k \Theta_k$ is symmetric, the supremum value is
\begin{align*}
    \sum_{i<j} \frac{\left(\sum_k \Theta_k\right)^2_{i,j}}{4(\eta_{i,j}+ \eta_{j,i})},
\end{align*}
where we interpret $\frac{c^2}{0}$ as zero when $c=0$ and $+\infty$ otherwise.

Thus, the Lagrangian dual of \eqref{eq:noneuclidean_worst_case} is exactly $\bar p_\delta^\textup{Int}(\bH,\bH^\textup{aux},\bG)$.\qedhere

\end{proof}

\begin{proof}[Proof of \cref{prop:block_lower_bound}]
Fix $n\geq1$ and $\delta\in(0,1)$. Let $\rho = \sqrt{1-\delta^2}$. All norms below are Euclidean.

\paragraph{Construction.}

Let $d_i$ and $e_i$ denote the $i$th columns of $M^{1/2}$ and $M^{-1/2}$ where
\begin{align*}
    M\coloneqq \frac{\rho^2}{2}\left(I + \mb1 \mb1^\intercal\right)\qquad\text{so that}\qquad
    M^{-1} = \frac{2}{\rho^2}\left(I - \frac{\mb1\mb1^\intercal}{n+1}\right).
\end{align*}
This ensures that $\ip{d_i,d_j} = M_{i,j}$, $\ip{e_i,e_j}= M^{-1}_{i,j}$ and that $\ip{d_i,e_j}$ is the indicator $i=j$. These will be our primal and dual bases.

Define
\begin{align*}
    \beta_i \coloneqq \frac{2(i-1)}{(n+1)\rho^2}\geq 0,\,\forall i=1,\dots,n\qquad
    a = \sum_{i=1}^n \beta_i d_i,\qquad
    \cP \coloneqq \set{\sum_{i=1}^np_i e_i:\, p\in [0,1]^n}.
\end{align*}

In $\R^n\times\R$, define
$y_0 \coloneqq (0,\delta)$, $z\coloneqq(0,0)$ and $u_i \coloneqq (d_i,0)$ for $i=1,\dots,n$.
Set
\begin{align*}
    C\coloneqq\conv\set{y_0,z,u_1,\ldots,u_n}\qquad\text{and}\qquad
    f_\delta(q,t) \coloneqq t + \delta^2 \max_{g\in\cP}\set{\ip{g,\frac{q}{\delta}-a}- \frac{1}{2}\norm{g}^2}.
\end{align*}

By construction, $\norm{u_i - u_j}= \rho$ for  $i\neq j$,
$\norm{y_0-z} = \delta$,
$\norm{z-u_i}=\rho$, and $\norm{y_0 - u_i} = 1$ for all $i$. Thus, $C$ has diameter $1$.
The function $f_\delta$ is the maximum of affine functions so is convex. Note that the maximizer $g\in\cP$ in the definition of $f_\delta$ is unique so that $f_\delta$ is differentiable and
\begin{align*}
    \grad f_\delta(q,t) = 
    (\delta \operatorname{proj}_{\mathcal P}(q/\delta-a), 1).
\end{align*}
Since projection is nonexpansive, $\grad f_\delta(q,t)$ is $1$-Lipschitz so that $f_\delta$ is $1$-smooth.

Since $0\in\cP$ and $\ip{a,g}\geq 0$ for all $g\in\cP$, we have that $f_\delta$ is nonnegative on $C$ and $f_\delta(z)= 0$, $f_\delta(y_0)=\delta$.

\paragraph{Zero-chain properties.}

Below the span of an empty set is interpreted at $\set{0}$.

We first show that if $0\leq k<n$ and $q\in\spann\set{d_1,\dots,d_k}$, then the first component of
$\grad f_\delta(q,t)$ belongs to $\spann\set{e_1,\dots, e_{k}}$.
Write $g\coloneqq \operatorname{proj}_{\mathcal P}(q/\delta-a)
    =\sum_{i=1}^n p_i e_i$ with $p\in[0,1]^n$ and
decompose $g = \bar g + h$ where $\bar g \coloneqq \sum_{j=1}^k p_j e_j$ and $h = \sum_{j>k}p_j e_j$.
Since $\bar g\in \cP$ and $\ip{q,h} = 0$, projection optimality gives
\begin{align*}
    0 &\geq \norm{\frac{q}{\delta} - a - g}^2 - \norm{\frac{q}{\delta} - a - \bar g}^2\\
    &= \norm{h}^2 + 2\ip{a + \bar g, h} =  \norm{h}^2 + 2\sum_{i>k}p_i\ip{a + \bar g, e_i} .
\end{align*}
The formula for $M^{-1}$ shows that each summand in the final sum is nonnegative as
\begin{align*}
    \ip{a + \bar g, e_i} &= \beta_i + \sum_{j=1}^k p_j \ip{e_j, e_i} = \frac{2(i-1)}{(n+1)\rho^2} - \frac{2}{\rho^2(n+1)}\sum_{j=1}^k p_j \geq \frac{2(i-1 - k)}{(n+1)\rho^2} \geq 0.
\end{align*}
We conclude that $h = 0$.

Next, fix the \LMO{} that returns the first minimizing vertex in the order $y_0, u_1,\dots, u_n, z$ and consider an arbitrary algorithm.
We will show inductively that for all $0\leq k<n$, 
$y_k \in \set{y_0, u_1,\dots, u_k}$ and that the first component of $g_k$ lies in $\spann\set{e_1, \dots, e_k}$.
This holds at $k= 0$ since 
$g_0 = (0,1)$.
By induction, the \LMO{} query $v_k$ defining $y_k$ has 
first component in $\spann\set{e_1,\dots, e_{k-1}}$. This implies $\ip{v_k, u_k} = \dots = \ip{v_k, u_n} = \ip{v_k, z} = 0$. Thus, the \LMO{} returns some element of $\set{y_0,u_1,\dots, u_k}$.
Next, the \FOO{} query point $x_k\in \conv\set{y_0,u_1,\dots,u_k}$ so that its first component is in $\spann\set{d_1,\dots, d_k}$. By the preceding paragraph, the first component of $g_k$ lies in $\spann\set{e_1, \dots, e_k}$.

Finally, the last \LMO{} query $v_n$ has first component in $\spann\set{e_1,\dots, e_{n-1}}$ so that the \LMO{} returns some element $y_n \in \set{y_0,u_1,\dots, u_n}$. We conclude that
\begin{align*}
    x_n \in \conv\set{y_0, u_1, \dots, u_n}.
\end{align*}

\paragraph{Lower bound.}
Set $w = \sum_{i=1}^n e_i \in \cP$. We can lower bound $f_\delta(q,t)$ by evaluating the maximum in its definition at $w$:
\begin{align*}
    f_\delta(q,t) \geq t + 
    \delta\ip{w,q}
    -
    \delta^2\left(\ip{w, a} + \frac{1}{2}\norm{w}^2\right).
\end{align*}
Note that $\ip{w, d_i} = 1$ for all $i$. Thus, the affine function $(q,t)\mapsto t + \delta \ip{w,q}$ equals $\delta$ at $y_0$ and each $u_1,\dots, u_n$, and hence also at $x_n$.
This shows that
\begin{align*}
 f_\delta(x_n)&\geq \delta - \delta^2 \left(\sum_i \beta_i + \frac{1}{2}\mb1^\intercal M^{-1}\mb1\right)\\
 &= \delta - \delta^2 \left(\frac{n^2}{(n+1)(1-\delta^2)}\right)  =\delta - \delta^2\left(\frac{n^2}{n+1}\right) - O(\delta^4).\qedhere
\end{align*}

\end{proof} 
\end{document}